\documentclass[11pt,letterpaper]{article}
\usepackage[margin=1in]{geometry}
\usepackage[T1]{fontenc}
\usepackage{lmodern,microtype,amsmath,amssymb,amsthm}
\usepackage[hidelinks,bookmarksdepth=3]{hyperref}
\usepackage[numbers]{natbib}
\usepackage{booktabs,tabularx,array}
\usepackage{listings}
\usepackage{tikz}
\usepackage{xurl}
\usetikzlibrary{positioning,arrows.meta,fit,calc,backgrounds}
\lstdefinelanguage{Lean}{
  morekeywords={theorem,example,def,noncomputable,structure,where,by,abbrev,import,sorry},
  sensitive=true, morecomment=[l]{--}, morecomment=[s]{/-}{-/}}
\newcommand{\challengeurl}{\href{https://github.com/smoralesduarte/kalai-d5-short/blob/eaa11ff849089bfc8b84a96e41ccc9ba9bd69911/Challenge.lean}{the public repository}}

\numberwithin{equation}{section}
\newtheorem{theorem}{Theorem}[section]
\newtheorem{lemma}[theorem]{Lemma}
\newtheorem{proposition}[theorem]{Proposition}
\newtheorem{corollary}[theorem]{Corollary}
\theoremstyle{definition}
\newtheorem{definition}[theorem]{Definition}
\newcommand{\sfac}{\mathrm{s}}
\newcommand{\conv}{\operatorname{conv}}
\hypersetup{pdftitle={Kalai's conjecture in dimension five: a short proof}}
\title{A Short Certified Proof of Kalai's \(3^d\) Conjecture in Dimension Five}
\author{Jes\'us \,A. De Loera, Ethan Fang, Shengtao Guo, Junwei Lu, \\ Santiago Morales, Yuan Yao, and Hailun Zheng}
\date{\today}
\begin{document}
\maketitle

\begin{abstract}
We present a short proof that every centrally symmetric polytope in five dimensions has at least $243$ faces, with minimum achieved precisely for Hanner polytopes. We also describe the process of formalizing our proof using Lean with the help of AI agents.
\end{abstract}

\section{Introduction}

The study of the enumerative questions about the number of faces of polyhedra 
is a classical but remains an active research area with many open problems (see e.g., \cite{BayerLee1993,BilleraBjorner2017,Kalai1994,KleeNovik2016,Novik2022} and references therein). Here we consider the case where $P$ is a centrally symmetric $d$-dimensional convex polytope; in 1989 Kalai conjectured that $P$ has at least $3^d$ faces \cite{Kalai1989} (here we are counting faces of all dimensions). 

Until now, this so-called ``$3^d$ conjecture'' was known to be true in dimension $d\leq 4$ \cite{SWZ} and 
for simple and simplicial polytopes \cite{Stanley1987}, answering a similar conjecture to due to Bárány and Lovász in \cite{BaranyLovasz1982}. The conjecture also holds for Hansen polytopes of split graphs \cite{FreijHenzeSchmittZiegler2013}, 
and polytopes symmetric about every coordinate hyperplane \cite{ChambersPortnoy2023,SanyalWinter2025}. 
At the same time, 
the equality case is conjectured to happen precisely for the \emph{Hanner polytopes}. 
These polytopes are obtained from the segment $[-1, 1]$ by repeatedly taking Cartesian products and free sums of copies and their images under invertible linear maps. The hypercube and the cross-polytope are two classic examples of Hanner polytopes. 
 
In this paper we show that the conjecture is also true when $d = 5$.

\begin{theorem}\label{thm:main}
Every centrally symmetric five-dimensional polytope has at least $243$ nonempty faces, with equality reached precisely for the Hanner polytopes.
\end{theorem}

The proof starts with proving and collecting multiple identities and inequalities on flag and face numbers that must be satisfied by 5-dimensional centrally symmetric polytopes and their facets; see Subsection \ref{subsec:identities} for details. In Subsection \ref{subsection:hanner} we find some conditions on facets that forces the polytope to be Hanner. 
In Subsection \ref{sec:bounds} we restrict a potential non-Hanner counterexample to an explicit description in Proposition \ref{prop:endpoint}. The actual proof of Theorem \ref{thm:main} proceeds via contradiction, showing that such a polytope would break some of the many prior identities or bounds. We note that many of the arguments in the last subsection depend on local analysis of $4$-polytopes (that are facets of $P$) and hence do not yet extend to higher dimensions.

For extra assurance of correctness, we also independently created a Lean formalization of the same proof, and of a prior longer proof we had found. We elaborate on the formalization process in Section~\ref{sec:lean} which we think is a good example of a template for future work. Links to the formalizations are given at the end of the paper. 

\paragraph{The role of AI.}

During the early stages of this project, we used the Odin Automatic AI Research Agent to discover the initial proof of the lower bound in July 2026. This initial proof spanned nearly 400 pages and involved extensive case analysis and computer-assisted verification. We note that an AI-generated proof (with Lean formalization) of similarly long length and method was posted in October 2026 in \cite{Kitamura2026}.

We decided against posting our initial proof due to its unreasonable length and the use of a large number of computational certificates that cannot be included in the manuscript itself. Instead, we spent the next few months simplifying the proof through many rounds of conversation with ChatGPT and our own analysis of the arguments, then we digested and rewrote the proof to meet human expert standards. In the process, we also managed to obtain the equality case characterization. The resulting proof we present in Section~\ref{sec:human} is much shorter, more human-readable, and avoids any large computational verifications. We hope that this proof might be more useful for future progress on the $3^d$ conjecture.

We also did autoformalizations of two proofs with the help of AI agents (see Section \ref{sec:lean}). The authors take full responsibility for what is presented in this document and the associated software.

\section{A short human-readable proof}
\label{sec:human}

Throughout this proof, we let $P$ be a centrally symmetric $5$-dimensional polytope. We use a circle superscript $P^{\circ}$ to denote the polar polytope of $P$, which will also be centrally symmetric. (The polar $F^{\circ}$ of a lower dimensional face $F$ will be taken in the affine subspace containing $F$, and we will generally only use its combinatorial type.) In what follows, we use $F$ to denote a face of $P$ and $K$ for a general polytope of arbitrary dimension.

\subsection{Identities and bounds on flag numbers} \label{subsec:identities}

\begin{definition}
    For an arbitrary $d$-dimensional polytope $K$ and dimensions $-1\leq i_1 < i_2 < \dots < i_k \leq d$, we use $f_{i_1\dots i_k}(K)$ to denote the number of $k$-tuple of faces $F_1, \dots, F_k$ of dimensions $i_1, \dots, i_k$ respectively, such that $F_j$ is contained in $F_{j+1}$ for every $j$. (Note that by convention, the empty set is the only $(-1)$-face of $K$.) Each such $k$-tuple is a \emph{$(i_1, \dots, i_k)$-flag} of $K$, and $f_{i_1\dots i_k}$ is hence also called a \emph{flag number} of $K$. Let $\sfac(K) = \sum_{i=0}^d f_i(K)$ be the total number of faces of $K$.
    
    When $K=P$, i.e., it is centrally symmetric we will often implicitly drop the $(P)$ in $f_{i_1\dots i_k}(P)$ for convenience; for example, $f_0$ refers to the number of vertices of $P$. (This argument may also be dropped if the polytope in question is clear.) We also denote $N=f_0+f_4, E=f_1+f_3$. Note that due to central symmetry, all faces and flags of $P$ come in antipodal pairs, so all flag numbers for $P$ are even.
\end{definition}

Recall the generalized Dehn-Sommerville relation~\cite{BB} valid for all polytopes:
For any $S\subseteq \{0, \dots, d-1\}$ and $a, b\in S\cup \{-1, d\}$ where $a < b$ and no elements in $S$ lie strictly between $a$ and $b$, we have \begin{equation}\tag{DS}\label{eq:flag-euler}
 \sum_{j=a+1}^{b-1}(-1)^{j-a-1} f_{S\cup\{j\}}(K)
 =\bigl(1-(-1)^{b-a-1}\bigr)f_S(K).
\end{equation}
Let $DS(S; a,b)$ denote this identity. Note that $DS(\varnothing; a, b)$ recovers the classic Euler characteristic identity. In particular, for a centrally symmetric $P$ we have $f_2 = E - N + 2$ and $\sfac(P) = 2E+3$. As another special case, when $b - a = 2$, we have $f_{S\cup \{a+1\}} (K) = 2 f_{S}(K)$.

Many bounds and identities in this section concerns face/flag numbers of a $4$-face of $P$.

\begin{definition}

For any 4-dimensional polytope $F$, denote
\[
 u(F)=f_1(F)-2f_0(F) \quad \text{ and } \quad 
 g(F)=f_{03}(F)-3f_0(F)-3f_3(F)+10.
\]
Note that $u(F) \geq 0$, with equality if and only if $F$ is a simple polytope. The value of $g(F)$ is equal to the stress dimension of $F$ after triangulating the $2$-faces of $F$ and treating the $1$-skeleton as a framework~\cite[Theorem~2.3]{SWZ}, and is therefore also nonnegative.

Let $U=\sum_{F \subset P} u(F)$ and $G=\sum_{F \subset P} g(F)$, where the sums are over one facet $F$ from each antipodal pair of $P$. Let $U^{\circ}$ and $G^{\circ}$ be the analogous sums for the polar polytope $P^{\circ}$. 
\end{definition}

\begin{definition}
For any polytope $K$, let $D(K)=f_{02}(K)-3f_2(K)$. This is the number of diagonals added when one triangulates every $2$-face of $K$.
\end{definition}

\begin{lemma}\label{lem:local}
\textup{(i)} With flag numbers taken in polytope $K$,
\begin{equation}\label{eq:polygon-ds}
 \begin{aligned}
  D(K)&=3f_0-f_1-6                         &&(\dim K=3),\\
  D(K)&=f_{03}-3f_3+f_0-f_1                &&(\dim K=4),\\
  D(K)&=f_{03}-f_{04}-3f_3+3f_0+3f_4-f_1-6        &&(\dim K=5).
 \end{aligned}
\end{equation}

\textup{(ii)} For a $4$-polytope $F$ and $R\in\{F,F^\circ\}$,
\begin{align}
 D(R)+f_0(F)+u(F)&=f_{03}(F)-3f_3(R)=3f_0(R)-10+g(F),\label{eq:local-stress}\\
 2D(R)+f_0(F)+u(F)&\le f_0(R)\bigl(f_0(R)-3\bigr)/2.\label{eq:packing}
\end{align}

\textup{(iii)} Every $4$-polytope $F$ satisfies
\begin{equation}\label{eq:polar-defect}
 D(F^\circ)\le 3u(F),
\end{equation}
with equality if every facet of $F$ is simple.
\end{lemma}
\begin{proof}
\textup{(i)} Let $d = \dim K$. Identity $DS(\{0\}; 0, d)$ allows us to express $f_{02}$ in terms of other $f_{0i}$'s, and Euler's equation expresses $f_2$ in terms of other $f_{i}$'s, so substituting them into $D=f_{02}-3f_2$ gives the desired identities, nothing that $f_{01} = 2f_1$.

\textup{(ii)} Euler's equation in the 4-dimensional $F$ gives $f_1-f_0=f_2-f_3$, so $f_1(R)-f_0(R)=f_0(F)+u(F)$ for $R\in \{F,F^\circ\}$. The four-dimensional case of~\eqref{eq:polygon-ds} now gives the first equality in~\eqref{eq:local-stress}. The second follows from the definition of $g(F)$, since polarity preserves $f_{03}$ and $f_0+f_3$.

Since every $2$-face of $R$ with $k$ sides has $k(k-3)/2 \geq 2(k-3)$ diagonals, a triangulation adds at most half of all the possible diagonals. The total number of diagonals is clearly bounded by the number of pairs of vertices minus number of existing edges, so we have \[2D(R) \leq \binom{f_0(R)}{2} - f_1(R) = \binom{f_0(R)}{2} - (f_0(R) + f_0(F) + u(F)),\] which gives the desired inequality.

\textup{(iii)} 
By polarity, $D(F^\circ)=f_{13}(F) - 3f_1(F)$. Taking $R=F^\circ$ in~\eqref{eq:local-stress} gives $f_{03}(F)=D(F^\circ)+4f_0(F)+u(F)=D(F^\circ)+2f_0(F)$. Substituting both identities gives
\[
 2f_{13}-3f_{03}=2(D(F^{\circ}+3f_1(F)) - 3(D(F^\circ)+2f_0(F)) = 3u(F)-D(F^\circ).
\]
Note that $2f_{13}-3f_{03}$ is the sum of $2f_1(J) - 3f_0(J)$ over facets $J$ of $F$, which is clearly nonnegative and vanishes if every facet is simple.

\end{proof}

\begin{lemma}\label{lem:euler}
In the centrally symmetric $5$-polytope $P$, we have
\begin{equation}\label{eq:ridge-count}
 U+\sum_F D(F^\circ)=2U^\circ=3f_3-\tfrac12 f_{04}-5f_4+G,
\end{equation}
where the sum is over one facet $F$ from each antipodal pair of $P$. We also have
\begin{equation}\label{eq:global}
f_{04}-4N+18-G-G^\circ=3E-9N+18-2(U+U^\circ) \geq 0.
\end{equation}
\end{lemma}
\begin{proof}

Throughout this proof, all sums over facets $F$ are taken to be one per antipodal pair (and so would be half of normal sums).

Since $f_{34} = 2f_3$ and $f_{034} = 2f_{03}$ by the Dehn-Sommerville identity~\eqref{eq:flag-euler}, we have \[G = \sum_{F} f_{03}(F) - 3f_0(F) - 3f_3(F) + 10 = f_{03} - 3f_3 - 3f_{04}/2 + 5f_4.\]

Summing~\eqref{eq:local-stress} with $R=F$ and $R=F^\circ$ respectively gives
\[
 U+\sum_F D(F)=f_{03}-3f_3-\tfrac12 f_{04} \quad \text{and} \quad
 U+\sum_F D(F^\circ)=f_{03}-2f_{04}.
\]
The second right-hand side is $2U^\circ$ by definition, so substituting the formula for $G$ gives~\eqref{eq:ridge-count}. Adding this equality to the polar version gives $2(U+U^\circ)-G-G^\circ=3E-f_{04}-5N$, which also establishes the first equality of~\eqref{eq:global}.

Using the expression for $U + \sum_F D(F)$ and five-dimensional case of~\eqref{eq:polygon-ds}, we can compute
\[
 2\sum_F D(F)-3D(P)=3E-9N+18-2U-(f_{03}-2f_{04})
                    =3E-9N+18-2(U+U^\circ).
\]

On the other hand, let $a_Q$ and $b_Q$ be the number of vertices of a $2$-face $Q$ of $P$ and the number of facets that contains it, respectively. Since $a_Q,b_Q\ge3$, we have $\sum_Q(a_Q-3)(b_Q-3)\ge0$ (this is over all $2$-faces, not one per pair). Since $a_Q - 3$ is the number of diagonals added in a triangulation of $Q$, this sum can also be expressed as 
\[
 \sum_Q(a_Q-3)(b_Q-3) = \sum_{Q} b_Q(a_Q - 3) - 3\sum_{Q} (a_Q - 3) = 2\sum_{F}D(F) - 3D(P),
\]
giving the desired inequality for~\eqref{eq:global}.

\end{proof}

Finally, we prove a $5$-dimensional analogue of \cite[Corollary~2.2]{SWZ} by adapting the proof to \cite[Theorem~2.1]{SWZ}.

\begin{proposition}\label{prop:stresses}
Every centrally symmetric $5$-polytope $P$ satisfies $f_{04}\ge4N-8$.
\end{proposition}
\begin{proof}
For a $d$-polytope $K$, consider a triangulation of its $2$-faces by adding $D(K)$ edges.
Define the space of \emph{equilibrium stresses}, which assigns a real weight to each edge (representing tension) so that at each vertex the corresponding weighted sums of incident edge vectors is zero. 
By~\cite[Theorem~2.3]{SWZ}, the dimension of this space (the \emph{stress dimension}) is equal to $(f_1(K)+D(K)) - (df_0(K)-\binom{d+1}{2})$. Using~\eqref{eq:polygon-ds}, the dimension is equal to zero when $d = 3$ and $g(K)$ when $d = 4$. (In particular, there are no nonzero equilibrium stresses on a $3$-polytope.)

Now perform this triangulation on $P$, ensuring that the triangulation is also centrally symmetric. The key to be able to find such triangulation is to order antipodal vertex pairs, rather than choosing an ordinary total order on individual vertices of $P$. Let the vertex pairs be
\[
\{v_1,-v_1\},\ldots,\{v_{f_0/2},-v_{f_0/2}\},
\]
and choose any total order on these pairs. Give \(v_i\) and \(-v_i\) the same position or rank in the order.

Every proper face of \(P\) contains at most one vertex from each antipodal pair—otherwise it would contain the segment \([v_i,-v_i]\) and hence the origin, impossible for a boundary face. Therefore, the pair-order restricts to a genuine total order on the vertices of every face. Then apply the usual pulling construction: In each face \(F\), take its lowest-ranked vertex \(v\). Recursively triangulate the facets of \(F\) not containing \(v\). Cone those triangulations to \(v\).
This produces compatible triangulations across all boundary faces and uses only the original vertices. Moreover, the lowest-ranked vertex of \(-F\) is \(-v\), so induction gives
\[
\mathcal T(-F)=-\mathcal T(F).
\]
Hence the resulting boundary triangulation satisfies
$-\mathcal T=\mathcal T$, and no simplex contains an antipodal pair.

The stress dimension in this case is equal to 
\begin{equation}\label{eq:edge-diagonals}
    T:= f_1 + D(P) - 5f_0 + 15 = 5 + G + (f_{04} - 4N + 8)/2.
\end{equation} 
Note that the desired bound is equivalent to $T \geq 5 + G$.

We also consider the subspace of \emph{symmetric stresses} of $P$, where each pair of antipodal edges have the same weight. Using the proof of \cite[Theorem 2.1]{SWZ}, the dimension $T^{sym}$ of this space is at least $(f_1+D(P)-5f_0)/2+10 = (T+5)/2$.

Now assume for the sake of contradiction that $f_{04} < 4N - 8$ (and hence $T < 5 + G$). From~\eqref{eq:global} we have $G + G^{\circ} \leq f_{04} - 4N + 18 < 10$, so by taking polar if necessary we may assume that $G\leq 4$. This means that at most four facet pairs can have nonzero $g$, so we can find two non-antipodal facets $F$ and $F'$ such that $g(F) + g(F') \geq G/2$. 

We show that there does not exist nonzero equilibrium stresses $\sigma$ of $F$ and $\tau$ of $F'$ such that $\sigma + \tau$ is centrally symmetric on $P$. In order for $\sigma + \tau$ to be symmetric, $\sigma$ must be supported on $F\cap (F' \sqcup (-F'))$, which consists of at most two vertex-disjoint $3$-faces; however, equilibrium stresses on these two faces must be zero as noted earlier, so $\sigma = 0$ and similar for $\tau$. Consequently, the two stress spaces supported on $F$ and $F'$ are independent from each other and also from the space of symmetric spaces, giving $T^{sym} + g(F) + g(F') \geq (T+5)/2 + G/2 > T$, which is a contradiction.

\end{proof}

\subsection{Hyperplanes containing most vertices and Hanner Polytopes} \label{subsection:hanner}

It is well-known that in a Hanner polytope, every pair of antipodal facets contain every vertex~\cite{Hanner1956}. In this section we show that if some hyperplane or pair of antipodal facet contains most vertices of the $5$-polytope $P$ (with at most $3^5$ faces), then it must be a Hanner polytope.

\begin{lemma}\label{lem:two-pair-cut}
Suppose that $P$ is a centrally symmetric $5$-polytope with $\sfac(P)\le3^5$. If a linear hyperplane (i.e.,\ one that passes through the origin) passes through all but at most two pairs of antipodal vertices of $P$, then $P$ is a Hanner polytope.
\end{lemma}

\begin{proof}
Assume without loss of generality that the hyperplane $L$ is the coordinate hyperplane $x_5 = 0$. If $L$ misses at most one vertex pair $\{v, -v\}$, then $P$ is clearly the free sum of a centrally symmetric 4-polytope $P_0$ contained in $L$ and the segment $[-v, v]$, which means that $\sfac(P) = 3\sfac(P_0)$. Since the $3^d$ conjecture is known for $d\leq 4$ with equality precisely for Hanner polytopes~\cite[Theorem~1.1]{SWZ}, we see that $P_0$ must be Hanner and so is $P$. Therefore, we can assume that $L$ misses exactly two vertex pairs $\pm v$ and $\pm v'$.

Performing a linear transformation preserving $L$ such that $v_5 = 1\geq v'_5 > 0$, swapping $v$ and $v'$ and taking antipodes if needed. 

Let $P_0 = P\cap L$. The faces of $P$ comprises of those whose relative interior intersect $L$ and those who do not; the former category is clearly in bijection with faces of $P_0$. For the latter category, call a face \emph{upper} if it is in the half-space $x_5 \geq 0$ (this accounts for half of the faces in the second category, the other half being the \emph{lower} faces).

Let $R$ be the projection $\pi$ of $P$ onto the linear hyperplane orthogonal to $v - v'$; note that $v$ and $v'$ will be projected to the save vertex $w$ of $R$. We now show that the number of upper faces is at least $\sfac(R)$ by establishing an injection from proper faces plus the empty face of $R$ to the upper faces. For each proper/empty face $F$ of $R$, let $\bar{F} = P\cap \pi^{-1}(F)$, which is a face of $P$. Consider the following cases: 
\begin{itemize}
    \item If $F$ contains $w$, then $\bar{F}$ contains both $v$ and $v'$, and we assign $F$ to $\bar{F}$.
    \item If $F$ contains $-w$, then $-\bar{F}$ contains both $v$ and $v'$. We assign $F$ to a maximal (proper) face of $-\bar{F}$ that contains $v'$ but not $v$.
    \item If $F$ contains neither $w$ nor $-w$, then $\bar{F}$ is contained in $L$. When $v'_5 < 1$, we assign $F$ to the face that is the convex hull of $\bar{F}$ and $v$. When $v'_5 = 1$, we let $G$ be the face that is convex hull of $\bar{F}$, $v$, and $v'$, and assign $F$ to a maximal face of $G$ that contains $v$ but not $v'$. (Note that this applies if $F = \varnothing$ as well.)
\end{itemize}
It is easy to see that the faces assigned to in different cases are distinct (since they contain a different subset of $\{v, v'\}$). It is also not difficult to see that in each case $F$ can be recovered from the face it is assigned to. This gives the desired injection.

Since both $P_0$ and $R$ are centrally symmetric $4$-polytopes, we have $\sfac(P) \geq \sfac(P_0) + 2\sfac(R) \geq 3^5$, so the inequalities must all take equal signs. In particular, both $P_0$ and $R$ must be Hanner polytopes.

Now let us revisit the assignment of faces of $R$. Since all upper facets $Q$ of $P$ must be assigned to by some face of $F$, it must be covered in one of the three cases. \begin{itemize}
    \item If $Q$ is assigned in the second case, then it is the proper face of some $-\bar{F}$ and hence cannot be a facet of $P$.
    \item If $Q$ is assigned in the first or third case, then it comes from a face $F$ of $R$ that does not contain $-w$. Since $R$ is Hanner, every facet of $R$ containing $F$ contains either $w$ or $-w$, so there exists one such facet $F^+$ that contains $w$. It is clear that $F^+$ is assigned to $\overline{F^+}$ which contains $Q$, so we must have $Q = \overline{F^+}$.
\end{itemize} 

Consequently, every upper facet of $P$ contains both $v$ and $v'$, and thus every lower facet contains both $-v$ and $-v'$. The remaining facets must then contain both $-v$ and $v'$ or both $v$ and $-v'$, forming antipodal pairs of \emph{side facets}. For convenience, call the facets containing $-v$ and $v'$ \emph{left facets} and their antipodes \emph{right facets}. It is clear that there must be at least one side pair or $P$ is not bounded, and if there is only one pair, then $P \cong R\times [0, v-v']$ is also Hanner. We therefore assume that there are at least two side pairs.

Let $X$ be the set of vertices that are in every left facet, and let $Y$ be the set of vertices in neither $X$ nor $-X$. Since every side facet corresponds to a facet of $P_0$ and every vertex of $Y$ is a vertex of $P_0$, the fact that $P_0$ is Hanner implies that every pair of side facets contain every vertex in $Y$. By the definition of $Y$, each vertex $y\in Y$ is in at least one left facet and one right facet. This also implies that each $y$ projects to a vertex of $R$ under $\pi$. Each upper facet of $P$ also projects to a facet of $R$, so by Hanner-ness of $R$ it must contain either the projection of $y$ or $-y$.

Now take an upper facet $Q$ of $P$, which contains half of the vertices of $Y$. It has exactly one ridge that contains $v'$ but not $v$ (or else some face assignment in the second case listed above is not unique, which makes the equality fail), so there is a unique left facet $Q_\leftarrow$ that intersects $Q$ along that ridge. It is not difficult to see that every vertex in $Y\cap Q$ must also belong to $Q_\leftarrow$.

We now show that $P$ is the free sum of $\conv(X)$ and $\conv(Y)$, which amounts to showing that the span of $X$ and $Y$ have trivial intersection. Suppose that there is a vector $u$ spanned both by $X$ and by $Y$. \begin{itemize}
    \item For any vertex $q$ in $P^{\circ}$ corresponding to a left facet $Q$ of $P$, since $q^T x = 1$ for every $x\in X$ (which includes $v$), there exists $\lambda\in \mathbb{R}$ such that $q^T u = \lambda$ for every such $q$. 
    \item For any $f\in P^{\circ}$ corresponding to an upper facet $Q$, since $q^T y = 1$ for every $y\in Y\cap Q \subseteq Q_\leftarrow$, we see that $q^T u = q_{\leftarrow}^T u = \lambda$ for every such $q$ as well. We also note that $q^T v = 1$ here as well.
\end{itemize}

Consequently, we have $q^T u = \lambda q^T v$ for every vertex $q\in P^{\circ}$, hence $u = \lambda v$. On the other hand, since $Y\subseteq L$ and $v\notin L$, we must have $\lambda = 0$, giving $P = \conv(X) \oplus \conv(Y)$. Again using the equality case characterization in lower dimensions, we conclude that $P$ is Hanner.
\end{proof}

Lemma \ref{lem:two-pair-cut} applies to higher dimensions as well, assuming that the $3^d$ conjecture and the equality characterization holds for all lower dimensions. Also, since a lower dimensional subspace can be raised to a higher dimension by adding one pair of antipodal vertex and a face is always contained in a subspace of one higher dimension, we obtain the following corollary:

\begin{corollary}\label{cor:hyperplane-reduction}
Suppose that $P$ is a centrally symmetric $5$-polytope with $\sfac(P)\le3^5$ that is not a Hanner polytope. A linear $r$-dimensional subspace ($r\le4$) contains at most $f_0/2+r-7$ pairs of antipodal vertices, and a nonempty $s$-face ($s\le3$) has at most $f_0/2+s-6$ vertices.
\end{corollary}

Note that by taking $s = 0$, we see that $f_0/2 - 6 \geq 1$, so $f_0 \geq 14$. By polarity we also get $f_4 \geq 14$.

\subsection{Local analysis to rule out counterexamples}
\label{sec:bounds}

In this section we combine the ingredients in the previous two sections as well as some more local analysis to rule out any potential counterexample to the main theorem. Throughout, assume (for the sake of contradiction) that $P$ is a centrally symmetric non-Hanner $5$-polytope with at most $243$ faces.

\begin{lemma}\label{lem:small-vertices}
Any counterexample polytope $P$ to Theorem~\ref{thm:main} satisfies $E\leq 120$, $N\le42$ and $18\leq f_0, f_4 \leq 24$.
\end{lemma}
\begin{proof}
Since $\sfac(P) = 2E + 3$, a non-Hanner polytope must have $2E + 3 \leq 243 \Rightarrow E\leq 120$. As $U,U^\circ\ge0$, the nonnegativity in~\eqref{eq:global} gives $N\le(E+6)/3\le42$. 

It remains to show rule out the cases $f_0 = 14$ and $f_0 = 16$. When $f_0 = 14$, Corollary~\ref{cor:hyperplane-reduction} with $s = 3$ forces every $3$-face to be a tetrahedron, so we have both $f_{03} = 4f_3$ and $D(P) = 0$. Equation~\eqref{eq:edge-diagonals} and Proposition~\ref{prop:stresses} then gives $f_1\ge 5f_0 - 10 = 60$. The five-dimensional case of~\eqref{eq:polygon-ds} gives $f_3-f_1=f_{04}-3N+6\ge N-2>0$, so $f_3 > 60$ and thus $E > 120$, it cannot be a counterexample.

When $f_0 = 16$, Corollary~\ref{cor:hyperplane-reduction} with $s = 2$ forces every $2$-face to be a triangle or a quadrilateral. If two of the quadrilaterals share an edge, there exists a hyperplane that contains all $6$ vertices of these two quadrilaterals, which contradicts the $r = 4$ case of Corollary~\ref{cor:hyperplane-reduction}. Therefore, any facet $F$ of $P$ contains at most two quadrilaterals (since it has at most $8$ vertices), giving $D(F) \leq 2$.

By subtracting the $R = F$ case of \eqref{eq:local-stress} from the $R = F^{\circ}$ case we get $D(F^\circ)-D(F)=3(f_3(F)-f_0(F))$. The left side is at least $-2$ and the right side is divisible by $3$, so $f_3(F)\ge f_0(F)$, and summing over one facet $F$ per antipodal pair gives \[f_3 = f_{34}/2 \geq f_{04}/2 \geq 2N - 4 = 2f_4 + 28.\] \eqref{eq:edge-diagonals} gives $f_1+D(P)\ge 5f_0 - 10 +G = 70 + G$, so adding the two inequalities gives $E\ge98+2f_4+G - D(P)$.

Let $X = f_{04} - 4N + 18 - G - G^\circ$. The proof of $X\geq 0$ in \eqref{eq:global} gives $X + 3D(P) = 2\sum_{F} D(F) \leq 2f_4$ since $D(F)\leq 2$ for every $F$, so 
\[
 360\ge3E\ge294+6f_4+3G+(X-2f_4)\ \Rightarrow\ f_4 \leq \lfloor(360-294)/4\rfloor = 16 .
\]

The same proof excluding $f_0 = 14$ can be used to exclude $f_4 = 14$, so we only need to consider $f_4 = 16$. The inequality above then becomes $3G + X \leq 2$, but $f_4 = 16$ itself also implies that the polar version also holds, which means that 
\[
 4\ge 3(G+G^\circ)+2X\ge 2(f_{04}-4N+18)\ge 20.
\]
So this case can be ruled out as well.
\end{proof}

To eliminate the remaining cases, we need several specialized lemmas on facets of $P$.

\begin{lemma}\label{lem:covering-pairs}
Let $F$ be a facet of $P$, and say that two vertices $x$ and $y$ \emph{covers} $F$ if every facet of $F$ contains at least one of the two vertices.
%For each vertex $x$ there is a linear form $L_x$ with $|L_x|\le1$ on $P_0$ whose maximum on $F$ is $1$, attained only at $x$, and which equals $-1$ at every covering partner of $x$. 
The segments $[x,-y]$ and $[-x,y]$ are a pair of antipodal edges of $\hat{F}:=\conv(F\cup(-F))$. This will be called a pair of \emph{cross edges}.
\end{lemma}
\begin{proof}
Work in the affine hyperplane that is spanned by $F$. It is well-known that there exists affine functionals $s_J$, one for each facet $J$ of $F$, such that each $s_J$ vanishes on $J$ and $\sum_J s_J = 1$ everywhere in the hyperplane. If we define $L_x = 1 - 2\sum_{x\in J} s_J$, then $L_x(x) = 1$, $L_x(y) = 1 - 2 = -1$, and takes values in $[-1, 1)$ everywhere else in $F$. 

These functionals can be extended to be linear functionals in $\mathbb{R}^5$, and the face defined by $L_x = 1, L_y = -1$ has precisely the two vertices $x$ and $-y$, giving the desired edge of $\hat{F}$.
\end{proof}

\begin{lemma}\label{lem:product-edges}
Let $F$ be a facet of $P$ such that $F\cup (-F)$ contains all but at most one pair of antipodal vertices of $P$, then $f_1(P)\ge64$ if $F \cong \Delta^3\times \Delta^1$ and $f_1(P)\ge66$ if $F \cong \Delta^2\times \Delta^2$.
\end{lemma}
\begin{proof}
Label the vertices of $F$ by an ordered pair $(i, j)\in [4]\times [2]$ or $[3]\times [3]$ depending on whether $F \cong \Delta^3\times \Delta^1$ or $\Delta^2 \times \Delta^2$.
Write $\hat{F}=\conv(F\cup(-F))$ as with the previous lemma. 

First consider the case that $P = \hat{F}$ (i.e.\ all vertices of $P$ are in $\pm F$). If $F \cong \Delta^3\times \Delta^1$ then $f_0 = 16$, which has been ruled out in Lemma~\ref{lem:small-vertices}. If $F \cong \Delta^2\times \Delta^2$, then one can easily check that there are $F$ has $18$ edges and $18$ covering pairs (a pair is covering if and only if the two labels disagree in both positions), yielding at least $2\cdot 18 + 18\cdot 2 = 72$ edges for $P = \hat{F}$.

Now suppose that $\pm F$ misses a single pair of vertices $\pm p$ of $P$. Suppose a face $K$ of $\hat{F}$ is not a face of $P$. It is easy to see that in $P$ either $p$ or $-p$ must then be connected to every vertex of $K$. Each of these edges from $\pm p$ will be called a \emph{new edge}.

When $F \cong \Delta^2\times \Delta^2$, let $x, y, z$ be a three vertices who pairwise form a covering pair (which is equivalent to the three labels contains $\{1, 2, 3\}$ exactly once each in each position). Note that there are six such triples each yielding $6$ disjoint cross edges between $F$ and $-F$, and each vertex is in two such triples. If a cross edge $[x, -y]$ is not an edge of $P$ (we say that this cross edge is \emph{lost}), then assume without loss of generality that $p$ is connected to both $x$ and $-y$ in $P$. Using the functionals from the proof of Lemma~\ref{lem:covering-pairs}, we see that $L_x(p) \geq 1$ and $L_y(p) \leq -1$, and in particular have different signs. Consequently, at most two antipodal pairs of cross edges between these three vertices can disappear in $P$. If $1$ pair disappears, then there are $2$ pairs of new edges; if $2$ pairs disappears, then there are $3$ pairs of new edges. Each pair of new edges is counted at most twice between different triples, so we can count such a pair as a single edge each triple of vertices to ensure no over-counting. With this accounting, each triple yields at least $\min(6, 4 + 2, 2 + 3) = 5$ edges of $P$, giving at least $2\cdot 18 + 6\cdot 5 = 66$ edges.

When $F \cong \Delta^3\times \Delta^1$, let $C_i$ be the pair of vertices labeled with $(i, 1)$ or $(i, 2)$ for $i\in [4]$, and let $R_i$ be the $3$-face of $F$ that contain the other six vertices. Note that neither $p$ nor $-p$ is in the same affine subspace spanned by $R_i$, since otherwise we contradict Corollary~\ref{cor:hyperplane-reduction} with $s = 3$. It is therefore clear that there is at least one pair of new edges from $\pm p$ to $\pm C_k$ each $k\in [4]$.

Let $C^+_i\subseteq C_i$ be the subset of vertices farthest away from the $3$-hyperplane containing $R_i$ (in case of a tie, include both vertices).
It is not difficult to set up linear functionals to see that for disjoint subsets $I, J\subseteq [4]$, $K_{I, J} := \conv((\cup_{i\in I} C_i)\cup (\cup_{j\in J} (-C^+_j))$ is a face of $\hat{F}$.

For each pair of indices $i\neq j$, there are at two cross edges in $K_{i, j}$ (which is either a triangle or a quadrilateral). Let $k\neq i, j$ be a third index. \begin{itemize}
\item If one of the two cross edges is lost, then $K_{ik, j}$ and $K_{i, jk}$ are both faces of $\hat{F}$ containing this edge that is not a face of $P$. This means that there will be a new edge from $p$ or $-p$ to each vertex of $C_k$ and $-C^+_k$, for at least three pairs of new edges.
\item If both cross edges are lost, then at least one of them is an edge of $-K_{j, i}$, so by the same argument as the previous case, there is a new edge to each vertex of $-C_k$ as well, giving at all four pairs of new edges in total.
\end{itemize}

We now count the number of cross and new edges of $P$ as following: For each pair of cross edges connecting $\pm C_i$ and $\pm C_j$, label one of them with $k$ and the other with $\ell$ (such that $\{i, j, k, \ell\} = [4]$); for each edge connecting $\pm p$ and $\pm C_i$, label both of them with $i$. We show that there are at least $8$ edges labeled $\ell$ for each $\ell\in [4]$. Let $i, j, k$ be the other three indices: \begin{itemize}
    \item If no cross edges between $\pm C_i, \pm C_j, \pm C_k$ are lost, then $6$ of the cross edges are labeled $\ell$ and at least $2$ new edges are labeled $\ell$.
    \item If all cross edges between a pair of $\pm C_i, \pm C_j, \pm C_k$ are lost, then $8$ new edges are labeled $\ell$.
    \item If neither of the two cases above hold, then there are at least $3$ cross edges and at least $6$ new edges labeled $\ell$.
\end{itemize}

Adding the $16$ edges in each of $\pm F$, $P$ has at least $2\cdot 16 + 4\cdot 8 = 64$ edges, as desired.
\end{proof}

\begin{lemma}\label{lem:full-square-edges}
Let $F$ be a facet with $f_0/2$ vertices, such that $f_0(F)+u(F)\le11$. If its polar $F^\circ$ has $7$ vertices and a quadrilateral $2$-face, then $f_1(P)\ge f_0(P)+46$.
\end{lemma}
\begin{proof}
By Corollary~\ref{cor:hyperplane-reduction} with $s = 3$, each facet of $F$ omits at least three vertices. Dually, each vertex of $F^{\circ}$ is omitted by at least three facets. In particular, no facet of $F^{\circ}$ has $6$ vertices (since the remaining vertex will be omitted by only this facet). Therefore, the two facets containing the quadrilateral $2$-face $B = \conv(w, x, y, z)$ are (combinatorially) square pyramids with apices $a,b$, and there is one more vertex $c$ that is not in either facet.

Every other facet meets $B$ in at most two vertices, so one omitting any of $a,b,c$ is a tetrahedron that contain the other two of $a, b, c$ as well a side of $B$. Since each vertex is omitted by at least three facets, and $a$ and $b$ are omitted by only one square pyramid. Both $a$ and $b$ must be omitted by at least two tetrahedra and $c$ must be omitted by at least one, so $ab, bc, ca$ must all be edges. The two tetrahedra omitting $a$ must use distinct sides of $B$, so $c$ has at least three neighbors in $B$. Counting the edges between $a, b, c$, the ones between $c$ and $B$, and the twelve edges of the two square pyramids gives at least $18$ edges for $F^{\circ}$. On the other hand, by Euler we have 
\[
f_1(F^{\circ})=f_0(F^\circ) + f_2(F^\circ)-f_3(F^\circ) =7+f_1(F)-f_0(F)=7+f_0(F)+u(F)\le18
\]
Thus we must have equality everywhere. In particular, $c$ is not connected to one vertex $w$ of $B$, and $f_1(F)=f_0(F)+11$.

We now show that $F$ has at least $12$ pairs of vertices that cover $F$ (in the sense of Lemma~\ref{lem:covering-pairs}). In $F^{\circ}$ this is the same as $12$ pairs of facets that contain every vertex.
Choose opposite corners $x,z$ among the three neighbors of $c$ on $B$. Each of the edges $cx,cz$ lies in at least three facets. No facet contains both edges since otherwise it would contain $B$ and $c$, so at least six facets contain $c$. We show that each of the six facets $K$ is part of at least two covering pairs, where the other facet does not contain $c$. \begin{itemize}
    \item If $K$ contains both $a$ and $b$, it is covering with either square pyramid.
    \item Otherwise $K$ is a tetrahedron, which we can assume without loss of generality has vertices $c, x, y, a$. This means that $K$ is covering with the two facets containing the triangle $bwz$ (one of which is a square pyramid). Note that neither facet contains $c$ since $cw$ is not an edge.
\end{itemize}
Since $F$ has $f_0/2$ vertices, we have $P = \hat{F}$, and Lemma~\ref{lem:covering-pairs} gives at least $24$ cross edges of $P$, so $f_1(P)\ge2f_1(F) + 24=f_0(P)+46$.
\end{proof}

\begin{lemma}\label{lem:polar-excess}
Let $F$ be a four-polytope. If $u(F)=1$, then $D(F^\circ)\le1$. If $u(F)=2$, then $D(F^\circ)\ne4$.
\end{lemma}
\begin{proof}
Define the \emph{excess} of a vertex $x\in F$ to be $\deg_F(x)-4$, where $\deg_F(x)$ is the number of edges at $x$. Note that the excess over all vertices is equal to $2f_1(F) - 4f_0(F) = 2u(F)$.

For an edge $e$ of $F$, let $3+h_e$ be the number of sides of the corresponding $2$-face in $F^{\circ}$ (or equivalently, the number of facets of $F$ containing $e$). It is not difficult to see that $D(F^\circ)=\sum_e h_e$. At either endpoint $x\in e$, the vertex in the vertex figure $F/x$ corresponding to $e$ has degree $3+h_e\le\deg_F(x)-1$. Each endpoint thus has excess at least $h_e$. Since the two endpoints contribute at least $2h_e$ excess, we must have $h_e\leq u(F)$. If some edge has $h_e=u(F)$, then no other edge can have positive $h$, so $D(F^\circ)=h_e$. This gives the desired bound when $u(F) = 1$.

For $u(F)=2$, the total excess is equal to $4$. If some $h_e = 2$ we are done as with the previous case, so it remains to exclude exactly four edges with $h_e = 1$. This can only happen if they collectively use exactly four vertices, each with excess one (i.e.\ is incident to five edges). In each vertex figure $F/x$, the five vertices have total degree $15 + \sum_{x\in e} h_e$, which must be even, so there must be an odd number of them with $h_e = 1$. However, there does not exist a graph with four edges on four vertices where each vertex has odd degree, so this case can be ruled out.
\end{proof}

For the remaining arguments of this section, we are going to give each facet $F$ a \emph{weight} $w(F)=2u(F)-g(F)$. %The sum of weights over one facet from each antipodal pair is $W:=2U-G$. Define $W^\circ = 2U^\circ - G^\circ$ as well.
\begin{lemma}\label{lem:facet-weights}
For a counterexample $P$ with $f_0\le20$ and $f_1\le64$, all simple facets are combinatorially equivalent to $\Delta^4$ or $\Delta^3\times \Delta^1$, both with weight zero, and all non-simple facets $F$ satisfy $w(F)\ge\max\{2,u(F)\}$. If $f_0=18$ and $f_1\le62$, all facet $F$ satisfy $w(F)\ge f_0(F)-5$.
\end{lemma}
\begin{proof}

Let $F$ be a facet of $P$, and let $n = f_0(F), h = f_3(F), u = u(F), w = w(F)$ for convenience. %Write $n=f_0(F)$ and $h=f_3(F)$. 
Clearly $n\le f_0(P)/2 \leq 10$. If $F$ is simple, then the possible facets are $\Delta^4$, $\Delta^3\times \Delta^1$, and $\Delta^2\times \Delta^2$ by the classification in~\cite[Lemma~2.19(i)--(iv)]{PUY}. The last case has $9$ vertices, so Lemma~\ref{lem:product-edges} gives $f_1\geq 66$, so it cannot be a facet. Similarly, the $\Delta^3\times\Delta^1$ cannot be a facet when $f_0 = 18$ and $f_1\leq 62$ due to Lemma~\ref{lem:product-edges}. One can verify that the other two possible facets both have $u = w = 0$, and for $F\cong \Delta^4$ we have $w = n - 5 = 0$.

Now assume that $F$ is non-simple. Substituting $D(F)=2n-10+u-w$ from~\eqref{eq:local-stress} into~\eqref{eq:packing} gives \[6u-4w\le(n-5)(n-8).\] 

When $n\le8$ this gives $2w\ge 3u$; since $u\geq 1$ whenever $F$ is non-simple, we have $w\geq 2$ and $w\geq u$, and the only way the inequality $w\geq n-5$ can fail is when $(n,u,w)=(8,1,2)$.

For the remaining cases ($(n,u,w) = (8,1,2)$ and $n \in \{9, 10\}$), first assume that $w\leq u+9-n$. The same bound then gives $2u\le(n-5)(n-8)+4(9-n)\le6$, so $u\leq 3$. By~\eqref{eq:local-stress} (with $R = F^{\circ}$) and~\eqref{eq:polar-defect},
\[
 3h-19\le D(F^\circ)=3h-10-n+u-w\le3u \ \Rightarrow\ h\leq u + 6.
\]
If $(n,u,w) = (8,1,2)$, \eqref{eq:local-stress} gives $D(F^\circ)=3f_3(F)-19\ge0$, so $h\ge7$. Otherwise, we have $n + u \geq 10$, so \eqref{eq:packing} with $R = F^\circ$ also gives $h \ge 7$. Thus $D(F^\circ)\ge2$ and Lemma~\ref{lem:polar-excess} gives $u\ge2$. This excludes the $(8,1,2)$ case. 
For $n\ge9$, we have $7\le h\le u+6\le9$. \eqref{eq:packing} with $R = F^\circ$ once again gives
\[
 2(n+u)\le20+(h-7)(h-8)\le20+(h-7)\le19+u,
\]
but $2n + u \geq 2\cdot 9 + 2 = 20$, which is a contradiction. Hence $w \geq u+10-n$ for $n\geq 9$. 

\begin{itemize}
    \item If $n = 9$, we have $w\geq u + 1 \geq \max\{2, u\}$, so it suffices to exclude the case where $f_0 = 18, f_1\leq 62$, and $w < 4$.
    \item If $n = 10$, we have $w\geq u$, so it suffices to exclude the case where $f_0 = 20, f_1\leq 64$ and $w = u = 1$.
\end{itemize}

For both cases we have $n = f_0/2$ and $n+w/2<11$. Since $w\le2u$ by definition, we have
\[
 10\le n+w-u\le n+w/2<11\ \Rightarrow \ n+w - u = 10 \ \Rightarrow \ n+u=2n+w-10\le11 \ \Rightarrow \ u\leq 2.
\]
\eqref{eq:local-stress} and \eqref{eq:polar-defect} gives $D(F^\circ)=3h-20 \leq 3u\leq 6$. Lemma~\ref{lem:polar-excess} excludes the case where $u = 2$ and $D(F^\circ) = 4$, so we must have $h = 7$ and $F^\circ$ has a single quadrilateral face. Lemma~\ref{lem:full-square-edges} therefore gives $f_1\ge f_0+46$, which simultaneously exclude both cases.
\end{proof}

\begin{proposition}\label{prop:endpoint}
A counterexample must have $f$-vector $(20, 60, 82, 60, 20)$ and satisfy $(2U-G)+(2U^\circ-G^\circ)\le8$.
\end{proposition}
Note that the quantity $(2U-G) + (2U^\circ-G^\circ)$ is the sum of facet weights over one facet per antipodal pair in both $P$ and $P^\circ$.
\begin{proof}

We first show that every facet $F$ of $P$ satisfies $f_0(F)\le 4f_3(F)-15$. Using~\eqref{eq:packing} with $R = F^{\circ}$, we see that $f_0(F)\leq f_3(F)(f_3(F)-3)/2$, which gives the bound when $f_3(F)\leq 6$. On the other hand, we also have $f_0(F)\leq f_0/2 \leq 12$, which gives the bound when $f_3(F)\geq 7$. 

If in addition we have $f_0\le20$, $f_1\le64$, Lemma~\ref{lem:facet-weights} gives $w(F)\ge u(F)$, so~\eqref{eq:local-stress} with $R = F^\circ$ gives the bound $3f_3(F)-10-f_0(F)=D(F^\circ)+w(F)-u(F)\ge0$. 

Summing each of $4f_3(F)\ge f_0(F)+15$ and $3f_3(F)\geq f_0(F)+10$ over one facet per antipodal pair and applying Proposition~\ref{prop:stresses} gives, respectively,
\begin{align}
  8f_3=4f_{34}&\ge f_{04}+15f_4\ge4f_0+19f_4-8, \label{eq:coarse-bound}\\
  3f_3=3f_{34}/2&\ge f_{04}/2+5f_4\ge2f_0+7f_4-4 . \label{eq:sharp-bound}
\end{align}

If $f_0=18$ and $f_1\le62$, summing $w(F)\geq f_0(F)-5$ from Lemma~\ref{lem:facet-weights} and using the polar form of~\eqref{eq:ridge-count} gives
\[
 \tfrac12(f_{04}-5f_4)\le 2U-G=3f_1-\tfrac12 f_{04}-5f_0+G^\circ-G.
\]
By~\eqref{eq:global} and $G\ge0$, $G^\circ-G\le f_{04}-4N+18$. Substituting this inequality into the one above gives $2f_1\ge96+f_4$.

Suppose $f_1\le56$. If $f_0\leq 18$ then $f_4\leq 2\cdot 56 - 96 = 16$, so we must have $f_0\ge20$. The polar version of \eqref{eq:coarse-bound} then gives $448\ge8f_1\ge19f_0+4f_4-8\ge444$, which is only possible when $f_1=56$ and $f_4=18$. Since $f_3 = E - f_1\le64$, we can apply the polar version of \eqref{eq:sharp-bound} to get $3f_1\ge32+7f_0\ge172$, contradicting $f_1\leq 56$. Using polarity and $E\le120$, we see that $f_1$ and $f_3$ are both between $58$ and $62$ inclusive.

Taking polar if necessary, assume without loss of generality that $f_0\le f_4$, so $18\leq f_0\le20$. \eqref{eq:sharp-bound} now gives $7f_4\le3f_3-2f_0+4\le154$, so if $f_4 = 22$ we must have $f_0=18$ and $f_3=62$. But then $f_1\geq (96+22)/2 = 59$, which contradicts $E\le120$. Thus $f_4\le20$.

Now we add~\eqref{eq:ridge-count} to its polar, and then use $E\le120$ and $f_{04}\ge4N-8$ to get
\[(2U-G)+(2U^{\circ}-G^{\circ}) = 3E-f_{04}-5N\le368-9N.\]

If $f_0=18$, we have $f_{04}\geq 4(18+f_4)-8 = 4f_4-64$, so $2U-G\ge(f_{04}-5f_4)/2\ge32-f_4/2$. \begin{itemize}
    \item For $f_4=18$ this gives $2U-G\geq 23$ and $2U^\circ-G^\circ\ge23$ by the same argument in polar form, but their sum is at most $368 - 9\cdot 36 = 44$, so this is impossible.
    \item For $f_4=20$ this gives $2U-G\ge22$, while using the polar form of Lemma~\ref{lem:facet-weights} and \eqref{eq:ridge-count} gives $2U^\circ-G^\circ\ge U^\circ\ge U/2\ge (2U-G)/4 \ge 5.5$, but their sum is at most $368 - 9\cdot 38 = 26$, so this is also impossible.
\end{itemize}

Hence $f_0=f_4=20$ and $(2U-G)+(2U^\circ-G^\circ)\le8$. \eqref{eq:sharp-bound} gives $3f_3\ge176$, so $f_3\geq 60$ and the same holds for $f_1$ by polarity. The fact that $E\le120$ then forces $f_1=f_3=60$, and $f_2 = 82$ by Euler.
\end{proof}

\begin{proof}[Proof of Theorem~\ref{thm:main}]
% TODO: recap proof by contradiction
Assume for the sake of contradiction that there exists a centrally symmetric non-Hanner polytope with at most $243$ faces. From the previous arguments of this section, especially Proposition~\ref{prop:endpoint}, we may assume that $P$ has $f$-vector $(20, 60, 82, 60, 20)$ and that $(2U-G) + (2U^\circ-G^\circ) \leq 8$.

If every facet of $P$ is simple, Lemma~\ref{lem:facet-weights} leaves only $\Delta^4$ and $\Delta^3\times \Delta^1$ as possible facets, with five and six ridges respectively. Since the average number of ridges of a facet is $2f_3/f_4=6$, all facets must be $\Delta^3\times \Delta^1$ (i.e.,\ a tetrahedral prism). For each triangle $2$-face of $P$, the number of facets containing it is equal to twice the number of tetrahedral ridges containing it, so the number of facets is at least $4$. Every quadrilateral $2$-face of $P$ is contained in at least $3$ facets. On the other hand, each facet has eight triangles and six quadrilaterals, so by double-counting we get $f_2\leq 20(8/4 + 6/3) = 80$, contradicting $f_2 = 82$.

Therefore some facet $F$ of $P$ must be non-simple. 
If a vertex $x$ of $F$ has a non-tetrahedral vertex figure $K=F/x$, then both $F$ and the facet of $P^\circ$ corresponding to $x$ are non-simple. Let $a$ be the number of the non-triangular $2$-faces of $K$ and $b$ be the number of non-simple vertices of $K$. (Note that $a$ and $b$ are dual to each other under polarity of $P$.) Each non-triangle comes from a $3$-face of $F$ that is non-simple at $x$, and the $3$-face must also belong to a second non-simple facet $F'$. Each $3$-face gives a distinct neighboring non-simple facet to $F$, all containing $x$, hence $a$ antipodal pairs of non-simple facets in addition to $\pm F$. Taking the polar similarly gives at least $1+b$ antipodal pairs of non-simple facets in $P^\circ$. By Lemma~\ref{lem:facet-weights} each pair has weight at least $2$, so $(2U-G) + (2U^\circ-G^\circ) \geq 2(1+a)+2(1+b)$. Since $(2U-G) + (2U^\circ-G^\circ) \leq 8$ we see that $a+b\le2$.

A face of $K$ has at most $f_0(K)-1$ vertices, and a vertex at most $f_0(K)-1$ neighbours. The $3$-dimensional case of \eqref{eq:polygon-ds} can be rewritten as 
\[2D(K)+\sum_{z\text{ vertex of }K}(\deg_K(z)-3)=3(f_0(K)-4).\]
Each non-triangular $2$-face of $K$ with $k$ vertices contributes $k-3\leq f_0(K)-4$ to $D(K)$ and each vertex of $K$ contributes $\deg_K(z) - 3\leq f_0(K)-4$ to the second term, so we have
$3(f_0(K)-4)\le(2a+b)(f_0(K)-4)$ and hence $2a+b\geq 3$, and dually $a+2b\ge3$. 
ince $a+b\le2$, we must have $a = b = 1$, and equality everywhere. (In particular, there are exactly $2$ antipodal pairs of non-simple facets in both $P$ and $P^\circ$.) The sole non-triangle $2$-face of $K$ therefore contributes exactly $f_0(K)-4$ to $D(K)$, making $K$ a pyramid.

Therefore, every vertex figure of $F/x$ is a pyramid (including tetrahedra), which has an equal number of vertices and $2$-faces. Summing over $x\in F$ gives $f_{03}(F)=2f_1(F)$, and expanding the definition of $w(F)$ gives \[w(F) = 2(f_1(F)-2f_0(F))-(f_{03}(F)-3f_0(F)-3f_3(F)+10) = 3f_3(F)-f_0(F)-10.\] Since $w(F) = 2$ for every non-simple $F$, we get that $f_0(F) = 3f_3(F)-12$ is a multiple of three that is at most $f_0/2 = 10$, so $f_0(F) \leq 9$.

At a non-simple vertex $x$ of $F$, the pyramid base of $F/x$ correspond to a non-simple $3$-face $J$, and the apex of $F/x$ corresponds to an edge $xy$ leaving $J$ that belongs to at least four $2$-faces, one per base vertex. Hence $F/y$ is also non-tetrahedral, and its base gives a different non-simple $3$-face $J'$ containing $y$. The facets on the other side of $J$ and $J'$ from $F$ are both non-simple as well, and since there can be at exactly four non-simple facets of $P$ (one of which is $-F$, which cannot be a neighbor of $F$), these two facets must be antipodal from each other. In particular, $J$ and $J'$ cannot share any vertices, so $f_0(F) \geq 2f_0(J) \geq 10$, which contradicts $f_0(F) \leq 9$.
\end{proof}

\section{A Lean Certification of the Proof}
\label{sec:lean}

In this section we describe our experience with supervised auto-formalization of the proof in from Section \ref{sec:human} in Lean with help from AI agents.
In fact, we formalized two different proofs of Theorem~\ref{thm:main}. In 
both versions AI agents wrote the formal proof while we supervised them and verified their work. We stress that we did this is an account with limited tokens and access to the top models.

\begin{itemize}
\item \emph{First formalization:} This was done for  different much-longer proof than the one we presented in Section \ref{sec:human}. It was human readable but more than a hundred pages long. It took three weeks and built a library of polytope theory.

\item \emph{Second formalization:} This was the short proof we wrote in  Section~\ref{sec:human}. This one took less than four days to formalize and it reused elements from the polytope library.
\end{itemize}
\noindent
Lean's kernel verifies both proofs. Together they cost less than 15 US dollars on a single seat
of the Claude team plan for scientists~\cite{ClaudeScientists}. To trust the written theorems in Section \ref{sec:human} are the same we formalized, it is
enough to read a few lines of definitions and statements. 

Let us first briefly discuss the first formalization. To be able to formalize a proof of more than a hundred pages, we had to set a limit for every Lean file of 500 lines and stated each definition in a standard, reusable form from polytope theory, so that later steps could build on earlier ones without rework. Most of the design and mathematical decisions, including those we explain in Table \ref{tab:decisions}, were also made during the first formalization. The code design paid off: the second formalization reused most of the resulting library and needed only 156 tasks versus 530 tasks for the first formalization. 

We focus now on the second formalization.
The agents followed the proof step by step, and other agents reviewed every change for faithfulness to the proof and for clean, reusable lemmas.

The Lean proof follows an earlier draft of Section~\ref{sec:human}, written before our team cleaned and simplified the proof by hand. 

\subsection{A Quick Overview of Lean and Mathlib}

A proof assistant is a computer program in which one writes definitions, theorems and proofs in a
formal language, and which checks every step of a proof using the axioms and rules of logic. Lean~\cite{Lean4} was chosen at it is a well-known programming language and proof assistant. that checks every logical step of a proof. 
In Lean, a small trusted program called the kernel does this check, so the tactics,
automation and AI agents that help construct a proof do not need to be trusted.

In Lean, one usually writes a proof as a sequence of tactics. A tactic replaces the goal, the
statement still to be proved, by finitely many new goals. Listing~\ref{lst:toy} formalizes the first
step of Section~\ref{sec:bounds}: by Euler's relation~\eqref{eq:flag-euler}, the hypothesis $\sfac(P)\le243$
reads $2E+3\le243$, and the tactic \texttt{omega}, a decision procedure for linear arithmetic over
the integers, deduces $E\le120$. While one writes the proof, a panel of the editor, called the infoview, shows the hypotheses
and the current goal, marked $\vdash$, as in the lower part of the listing.

\begin{lstlisting}[float=h, caption={A tactic proof and, below it, the goal state that Lean
displays before the tactic runs.}, label={lst:toy}]
example (E : ℕ) (h : 2 * E + 3 ≤ 243) : E ≤ 120 := by
  omega
--------------------------------------------------------------
E : ℕ
h : 2 * E + 3 ≤ 243
⊢ E ≤ 120
\end{lstlisting}

\begin{lstlisting}[float=t, caption={The definitions and the bound, as stated in
\texttt{Challenge.lean}; the full file is at \challengeurl.}, label={lst:statement}]
abbrev E5 : Type := EuclideanSpace ℝ (Fin 5)

def PolytopeSet (P : Set E) : Prop :=
  ∃ S : Finset E, P = convexHull ℝ (S : Set E)

def FullDim (P : Set E) : Prop :=
  affineSpan ℝ P = ⊤

def CentralAt (c : E) (P : Set E) : Prop :=
  ∀ x ∈ P, AffineEquiv.pointReflection ℝ c x ∈ P

structure IsFaceOf (F P : Set E) : Prop where
  convex : Convex ℝ F
  isExtreme : IsExtreme ℝ P F

noncomputable def faceCount (P : Set E) : ℕ :=
  Nat.card {F : Face P // (F : Set E).Nonempty}

theorem kalai_d5_bound (P : Set E5) (c : E5) (hP : PolytopeSet P) (hfull : FullDim P)
    (hc : CentralAt c P) : 243 ≤ faceCount P
\end{lstlisting}

Mathlib~\cite{Mathlib} is a single, unified library of mathematics in Lean, built by its community.
It covers much of undergraduate mathematics but almost none of the theory of convex polytopes
(Table~\ref{tab:mathlib}). The formalization had to build this theory first. Its design follows the Polyhedra in Lean
project~\cite{PolyhedraLean}, which is building polyhedral theory for Mathlib but does not yet cover what this proof needs (Table~\ref{tab:decisions}).

\begin{table}[b]
\centering
\small
\begin{tabular}{@{}ll@{}}
\toprule
In Mathlib & Formalized here \\
\midrule
convex hulls & faces of a polytope \\
extreme points & Euler's relation for polytopes \\
polar of a convex set & duality between the faces of $P$ and $P^\circ$ \\
Carath\'eodory's theorem~\cite{Caratheodory1907} & rigidity of frameworks~\cite{Dehn1916,Whiteley1984} \\
Krein--Milman theorem~\cite{KreinMilman1940} & Hanner polytopes~\cite{Hanner1956} \\
\bottomrule
\end{tabular}
\caption{Convex geometry in Mathlib, and the prerequisites formalized here. For the theory of
polytopes, see~\cite{Ziegler1995}.}
\label{tab:mathlib}
\end{table}

\subsection{Formalization of definitions and statements}

To trust the formal proof, we only have to check that the definitions and the statement of
Theorem~\ref{thm:main} are correct. Lean checks the proof itself. Listing~\ref{lst:statement}
shows the definitions and the statement as they appear in the file \texttt{Challenge.lean}. The definitions depend only on Mathlib. The theorem \texttt{kalai\_d5\_bound} reads:
if $P\subseteq\mathbb{R}^5$ is a full-dimensional polytope that is centrally symmetric about a point
$c$, then $P$ has at least $243$ nonempty faces.

The file \texttt{Challenge.lean} defines three notions.
\begin{itemize}
\item \emph{Polytope:} The convex hull of a finite set of points. It is centrally symmetric about
$c$ if the reflection $x\mapsto2c-x$ maps it into itself.
\item \emph{Face:} A convex extreme subset of $P$: a convex subset $F\subseteq P$ such that, whenever an open segment with
endpoints in $P$ meets $F$, both endpoints lie in $F$. For polytopes these are exactly the usual
faces, including $\emptyset$ and $P$, so \texttt{faceCount} is $\sfac(P)$.
\item \emph{Hanner polytope:} Built from the point $\{0\}$ and centered segments $[-v,v]$ by
products and free sums in complementary subspaces.
\end{itemize}
\noindent
The file then states the equality case of Theorem~\ref{thm:main}: $P$ has exactly $243$ nonempty
faces if and only if $P-c$ is a Hanner polytope.

We wrote these definitions and statements ourselves, with help from Loogle~\cite{Loogle} and Claude
Code. Loogle is a search engine for the definitions and theorems of Lean and Mathlib. We used it to
check every Mathlib definition that \texttt{Challenge.lean} relies on.

A separate program, the comparator of the Lean Focused Research Organization (FRO)~\cite{Comparator}, checks that the proofs
prove exactly these statements and use only the three standard axioms of Lean: propositional
extensionality, quotient soundness and the axiom of choice. It also checks the proofs a second
time with nanoda~\cite{Nanoda}, a type checker written independently of Lean. Both formalizations
are posted in the Palomar registry of Lean-verified mathematics~\cite{Palomar}.

\subsection{Understanding the structure of the proof and BLUEPRINT}\label{sec:blueprint}

\begin{figure}[tbp]
\centering
\begin{tikzpicture}[
  font=\small, node distance=4.5mm and 3mm,
  pstep/.style={draw, rounded corners=2pt, align=flush center, text width=10.6cm, inner sep=4pt},
  tool/.style={draw, rounded corners=2pt, align=flush center, text width=3.15cm, inner sep=3pt,
               fill=gray!12, minimum height=1.75cm},
  meta/.style={font=\scriptsize, text=black!65},
  arr/.style={-{Stealth[length=2mm]}, semithick}]
\node[tool] (t1) {Euler and incidence identities\\[1pt]{\scriptsize Lem.~\ref{lem:local}, Lem.~\ref{lem:euler}\\ Lean: 8.7K lines}};
\node[tool, right=of t1] (t2) {Rigidity and antipodal stresses\\[1pt]{\scriptsize Prop.~\ref{prop:stresses}\\ Lean: 9.4K lines}};
\node[tool, right=of t2] (t3) {Local geometry of four-polytopes\\[1pt]{\scriptsize
  Lem.~\ref{lem:polar-excess}\\ Lean: 21K lines}};
\node[tool, right=of t3] (t4) {Hanner polytopes; dimension $\le4$\\[1pt]{\scriptsize
  Lem.~\ref{lem:two-pair-cut}\\ Lean: 5.8K lines}};
\node[tool, below=2.5mm of t1.south west, anchor=north west, text width=13.95cm, minimum height=0pt]
  (t0) {Polytope foundations: faces, ranks, polarity, vertex figures, products and free sums
  \quad \mbox{\scriptsize Lean: 19K lines}};
\begin{scope}[on background layer]
\node[draw=black!40, dashed, rounded corners=3pt, fit=(t1)(t4)(t0), inner sep=4pt,
      label={[meta, anchor=south east]north east:prerequisites: 64K lines of Lean library}] (tools) {};
\end{scope}
\node[pstep, below=7mm of tools] (s0) {Suppose $P=-P$ is not Hanner and $\sfac(P)\le243$,
  that is, $E\le120$.\\[1pt]
  {\scriptsize Incidence bounds of Section~\ref{sec:human} applied to $P$ \qquad Lean: 1.4K new lines}};
\node[pstep, below=of s0, very thick] (s1) {\textbf{Hyperplane reduction.} A linear hyperplane missing
  at most two vertex pairs forces $P$ to be Hanner.\\[1pt]
  {\scriptsize Lem.~\ref{lem:two-pair-cut} \qquad Lean: 9.2K new lines}};
\node[pstep, below=of s1] (s2) {\textbf{Small vertex counts.} Every ridge misses at least three vertex
  pairs, and $f_0,f_4\ge18$.\\[1pt]
  {\scriptsize Lem.~\ref{lem:small-vertices} \qquad Lean: 3.1K new lines}};
\node[pstep, below=of s2, dashed, very thick] (s3) {\textbf{Exact face numbers.} $f_0=f_4=20$, $f_1=f_3=60$, and
  every facet is simple.\\[1pt]
  {\scriptsize Paper: Lem.~\ref{lem:facet-weights}. \quad Lean, formalized variant: a covering
  inequality, full facets, triangle-product facets \qquad 7.8K new lines}};
\node[pstep, below=of s3] (s4) {\textbf{Final count.} Every facet is a tetrahedral prism, so
  $82=f_2\le80$, a contradiction.\\[1pt]
  {\scriptsize Proof of Thm.~\ref{thm:main} \qquad Lean: 1.7K new lines}};
\node[pstep, below=of s4, very thick] (s5) {\textbf{Theorem~\ref{thm:main}.} $\sfac(P)\ge243$, with
  equality exactly for Hanner polytopes.\\[1pt]
  {\scriptsize Lean: \texttt{kalai\_d5\_bound}, \texttt{kalai\_d5\_equality}}};
\draw[arr] (tools) -- (s0);
\draw[arr] (s0) -- (s1);
\draw[arr] (s1) -- (s2);
\draw[arr] (s2) -- (s3);
\draw[arr] (s3) -- (s4);
\draw[arr] (s4) -- (s5);
\end{tikzpicture}
\caption{The structure of the proof. Gray boxes are prerequisites, and white boxes are the proofs that were not in litrature. We counted the lines of the Lean files that the main theorems import. There are 87K lines in total: 64K for the prerequisites and 23K for the new argument. In the dashed step, the Lean
proof follows the an earlier draft instead of this paper. The blueprint of Section~\ref{sec:blueprint} expands every box.}
\label{fig:scheme}
\end{figure}
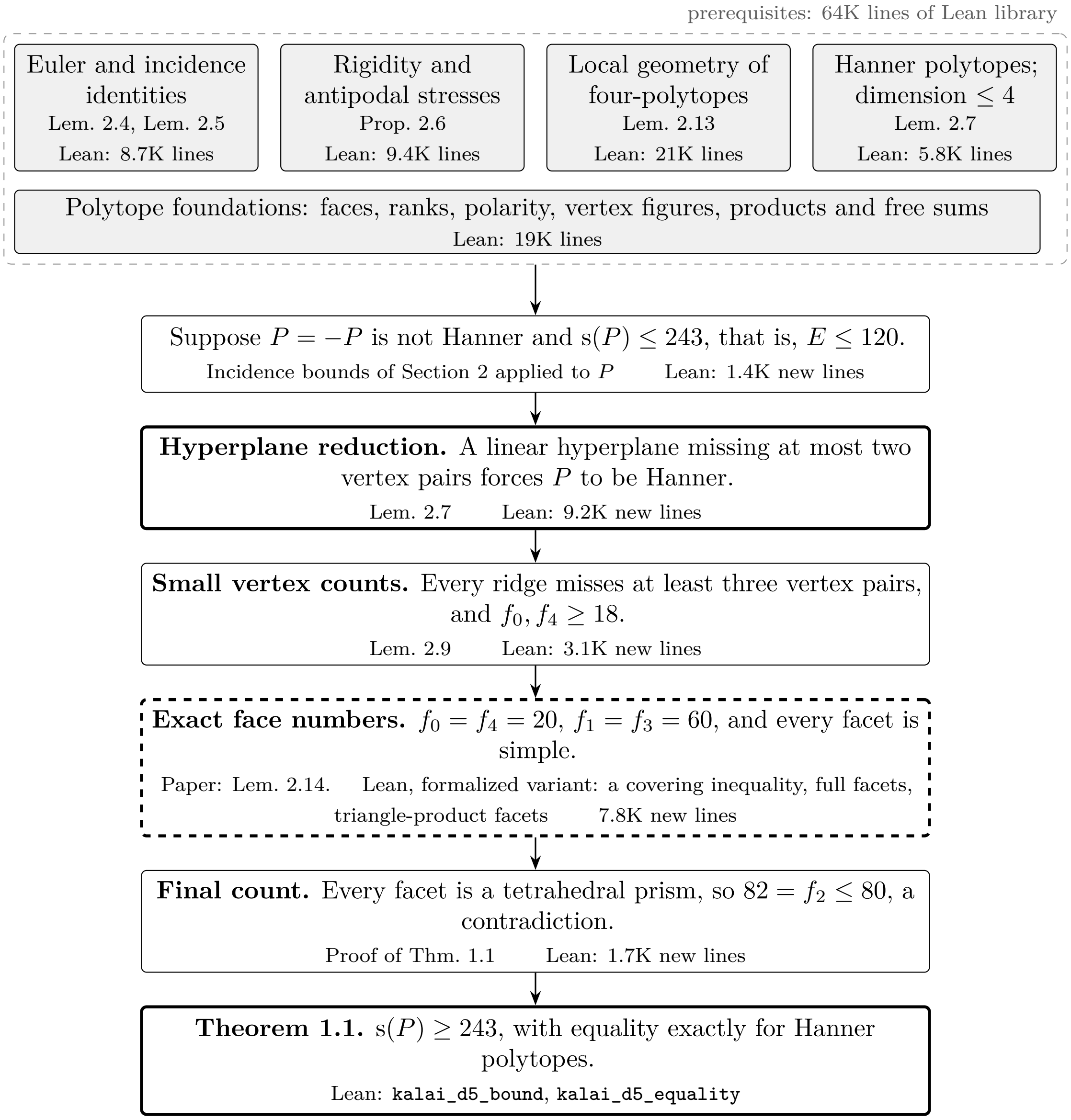

Figure~\ref{fig:scheme} shows the structure of the proof and the number of lines of Lean in each
step. Most of the code proves prerequisites (gray boxes), which were written mainly during the
first formalization. The argument of Section~\ref{sec:human} (white boxes) takes the rest, and
three quarters of it goes into two steps: the hyperplane reduction and the exact face numbers.

A blueprint is a document that splits a proof into small statements and links each statement to
its Lean proof. We used leanblueprint~\cite{LeanBlueprint}, which displays a blueprint as a website with a dependency graph and is the tool behind the formalizations of the polynomial Freiman--Ruzsa conjecture~\cite{PFRLean} and of Fermat's Last Theorem~\cite{FLTLean}. The loop worked from a blueprint of about 180 statements and updated it as it went. Its dependency graph is too large to read at a glance, so we also built a smaller one from the Lean code. It has 33 nodes, one for each step of the proof that the main theorems use. Each node is a Lean theorem, and an arrow from one node to another means that the proof of the second depends on the first. Clicking a node shows its statement as Lean prints it. The blueprint and this graph are in the repository of the formalization.

\subsection{A generation--verification loop}

We constructed a generation--verification loop of AI agents to write the Lean code. Some agents
write proofs, and Lean and other agents check them. Before starting the loop, we planned the
formalization with GPT-6 Astra. The plan set out the order of the steps and which hard steps to attack
first. The agents were Claude Opus~5.5, running in
Claude Code on a single computer. We supervised the loop, as Section~\ref{sec:decisions}
describes.

Our loop uses the same idea as AlphaEvolve~\cite{AlphaEvolve} and
autoresearch~\cite{Autoresearch}. AI agents propose changes to the code, and a fixed evaluator
decides which changes to keep. Our evaluator, the gate, accepts a change only if it passes four
checks: (1) The code compiles. (2) Lean's kernel verifies every proof. (3) Every theorem depends only on the three standard axioms of Lean. (4) The statements of previously accepted theorems are unchanged.

\begin{figure}[tbp]
\centering
\begin{tikzpicture}[
  font=\footnotesize, node distance=4mm and 4.5mm,
  box/.style={draw, rounded corners=2pt, align=flush center, text width=2.05cm, minimum height=1.45cm,
              inner sep=2pt},
  side/.style={draw, rounded corners=2pt, align=flush center, inner sep=3pt, fill=gray!8},
  lbl/.style={font=\scriptsize, text=black!70},
  arr/.style={-{Stealth[length=2mm]}, semithick}]
\node[box] (plan) {\textbf{Planner}\\[1pt]{\scriptsize chooses the next task from the blueprint}};
\node[box, right=of plan] (auth) {\textbf{Author}\\[1pt]{\scriptsize does the task in its own copy of the project}};
\node[box, right=of auth, very thick, fill=gray!8] (gate) {\textbf{Gate}\\[1pt]{\scriptsize compilation, kernel
  check, axioms, unchanged statements}};
\node[box, right=of gate] (crit) {\textbf{Critics}\\[1pt]{\scriptsize mathematics, faithfulness,
  definitions, statements}};
\node[box, right=of crit] (acc) {\textbf{Final review}\\[1pt]{\scriptsize approves the
  change}};
\node[box, right=of acc] (merge) {\textbf{Merge}\\[1pt]{\scriptsize adds the change to the shared
  project}};
\draw[arr] (plan) -- (auth);
\draw[arr] (auth) -- (gate);
\draw[arr] (gate) -- (crit);
\draw[arr] (crit) -- (acc);
\draw[arr] (acc) -- (merge);
\draw[arr] ([xshift=-3mm]gate.north) to[out=125, in=55] node[lbl, fill=white, inner sep=1pt] {fails}
  ([xshift=3mm]auth.north);
\draw[arr] (crit.north) to[out=135, in=45] node[lbl, above] {problems found (at most three rounds)}
  (auth.north);
\node[side, text width=2.35cm, above=9mm of plan] (human) {\textbf{Human supervisor}\\
  {\scriptsize plan, decisions, notes}};
\draw[arr] (human) -- (plan);
\node[side, text width=2.35cm, below=7mm of auth] (lean) {\textbf{Lean via MCP}\\
  {\scriptsize goals, errors, search}};
\draw[{Stealth[length=2mm]}-{Stealth[length=2mm]}, semithick] (lean) -- (auth);
\draw[arr] (merge.south) -- ++(0,-2.0) -| node[lbl, pos=0.25, below] {next task} (plan.south);
\end{tikzpicture}
\caption{One task in the loop. The agents cannot change the gate. We write the plan and the
decisions and steer the planner; the agents do everything else.}
\label{fig:loop}
\end{figure}
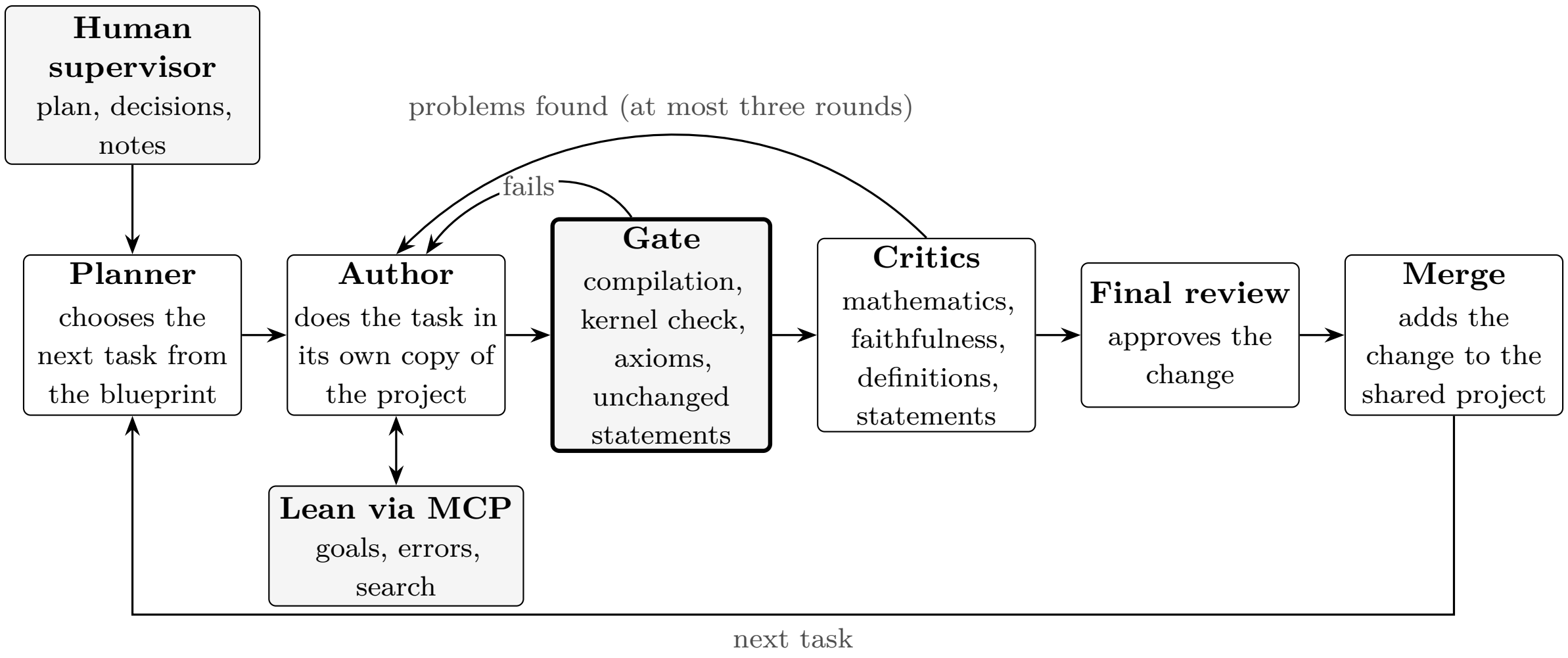

The loop handles each task in four stages: planning, writing, checking and review
(Figure~\ref{fig:loop}). In the planning stage, an agent called the planner chooses the next task
from the blueprint, starting with the hardest steps. A task consists of writing a blueprint
statement, proving a statement in Lean, or making a design decision. Next, in the writing stage,
another agent, the author, does the task in its own copy of the project. The gate then checks
the result and returns it to the author if it fails. Once the result passes the gate, the review
stage begins. Agents called critics look for mathematical errors, departures from the written proof,
misuse of existing definitions, and changes to the statements in \texttt{Challenge.lean}, and the
author has at most three rounds to fix what they find. Finally, another agent approves the
change, and the loop adds it to the shared project. In this way, Lean verifies every change and
other agents review it before it becomes part of the proof. The second formalization took 156
tasks, and the first took 530.

The agents work with Lean as a human does, by reading goal states and error messages. They
connect to Lean through the Model Context Protocol (MCP)~\cite{MCP}, a standard way for AI agents
to use outside tools. The lean-lsp-mcp server~\cite{LeanLSPMCP} shows them what a human sees in
the editor: the error messages, the goal at any point of a proof, and the type of any expression.
It also lets them search Mathlib with LeanSearch~\cite{LeanSearch}, which accepts questions in
natural language, and with Loogle, which searches by the form of a statement. An agent writes a
few lines, reads Lean's response, fixes the errors, and repeats until the proof compiles.

\subsection{Steering the loop with human feedback}
\label{sec:decisions}

We steered the loop by making decisions about how the proof should be formalized. We made some
of them before starting the loop and others while it ran, by sending notes to the planner.
Table~\ref{tab:decisions} lists some of the main ones.

Two decisions shaped the formalization most. We defined faces geometrically, as convex extreme
subsets of $P$. The loop then had to build the theory of faces on top of Mathlib, but every
combinatorial fact in the proof follows from the geometry. We also required the equality case to
identify Hanner polytopes by their geometry, so the loop had to reconstruct $P$ from products and
free sums, as opposed to matching its face numbers.

\begin{table}[tbp]
\centering
\small
\renewcommand{\arraystretch}{1.2}
\begin{tabularx}{\textwidth}{@{}>{\raggedright\arraybackslash}p{2.6cm}>{\raggedright\arraybackslash}X>{\raggedright\arraybackslash}X@{}}
\toprule
& \textbf{Decision} & \textbf{Reason} \\
\midrule
Polytope & The convex hull of a finite set in $\mathbb{R}^5$, full-dimensional and centrally
  symmetric about a point $c$. &
  The statement uses only Mathlib definitions. \\
Face & A convex extreme subset of $P$, in Mathlib's sense. &
  The Polyhedra in Lean library did not build with our version of Mathlib. We built a small
  theory of faces on Mathlib and checked that it agrees with theirs. \\
Polarity & The polar lives in the dual space, and face duality is proved directly. &
  Mathlib has no Minkowski--Weyl theorem, which a proof through cones would need. \\
Hanner polytope & Built from $\{0\}$ and segments $[-v,v]$ by products $A+B$ and free sums
  $\operatorname{conv}(A\cup B)$ in complementary subspaces. &
  Mathlib has no Hanner polytopes. This definition stays inside one space, so faces and sections
  of $P$ can be Hanner without choosing coordinates. \\
Combinatorial type & ``$F$ is a tetrahedral prism'' means that the face lattice of $F$ is
  isomorphic to that of $\Delta_1\times\Delta_3$. &
  Faces of $P$ lie in subspaces of $\mathbb{R}^5$ of lower dimension. Comparing face lattices
  gives names such as ``prism'' a precise meaning without moving the faces. \\
Polar of a facet & Characterized by a property that holds for every interior point. &
  The written proof does not fix the interior point, and Mathlib's polar is taken about the
  origin of the whole space. \\
Rigidity & Rigidity of $P$ in its actual coordinates, through stresses; Dehn's theorem by
  Cauchy's sign-change argument. &
  Mathlib has no planar graphs and no Jordan curve theorem. Cauchy's argument uses only the
  polygons of $P$, and stresses avoid the $g$-theorem. \\
\bottomrule
\end{tabularx}
\caption{Some of the main decisions of our formalization.}
\label{tab:decisions}
\end{table}

Lean requires a proof of every result that a proof uses. The loop therefore proved the two results that the proof cites, and we decided
which version of each one to formalize. The first is the theorem of Sanyal, Werner and
Ziegler~\cite[Theorem~1.1]{SWZ}: every centrally symmetric polytope of dimension $d\le4$ has at
least $3^d$ nonempty faces, with equality only for Hanner polytopes. The second is the rigidity
theorem behind the stress counts~\cite[Theorem~2.3]{SWZ}, which rests on theorems of Dehn and
Whiteley~\cite{Dehn1916,Whiteley1984}. We chose stresses to avoid the machinery of the
$g$-theorem~\cite{Stanley1980,BilleraLee1981}. For Dehn's theorem, we chose Cauchy's sign-change
argument, which avoids planar graphs and the Jordan curve theorem. In the end, the formal proof
depends only on Mathlib and the three standard axioms of Lean.

Formalizing a proof brings out the steps it leaves implicit, even when the proof is correct. The
agents found no errors in our written proof, but many implicit steps, and the loop flagged each
one for us to review.

For example, one step of the original written proof assumed $f_3(F)\le7$ for a facet $F$ and then argues
as if $f_3(F)=7$. The case $f_3(F)\le6$ was never treated, but the agents closed it with a short
separate argument. Formalization brings out subtleties that even a careful reader may have missed.

\subsection{Takeaways and Comparison}
\label{sec:lessons}

We did not spend more than 15 USD to complete both our formalizations. We find that autoformalizing long papers of research mathematics is now accessible. 

The polytope library is an important part of this work that others can reuse or replicate. It includes faces, polarity, products and free sums, Euler's relation, rigidity, Hanner polytopes, and the theorem of Sanyal, Werner and Ziegler. Our code does not meet the high standards of Mathlib, which come from years of careful community review and a desire for high abstraction. Still, we consider our definitions sufficiently readable and general. Our formalization also proves the prerequisites only in the level of generality that our proof needs. Its definitions and design decisions could help in building the theory of polyhedra in Mathlib and in the ongoing Polyhedra in Lean project~\cite{PolyhedraLean}.

Lastly, we present a comparison of what we did with the earlier work by \cite{Kitamura2026}. We also note that their presented proof is 240 pages long with certification that requires not just Lean, but independent verifications of 

\begin{table}[h]
\centering
\small
\begin{tabular}{@{}lrrrl@{}}
\toprule
& Lines of code & Lines in total & Files & Proves \\
\midrule
GitHub repo by \texttt{KitaKen1}~\cite{Kitamura2026} & 234{,}033 & 271{,}065 & 978 & bound only \\
Our First formalization & 91{,}225 & 124{,}744 & 483 & bound and equality \\
Our Second formalization & 23{,}526 & 31{,}921 & 139 & bound and equality \\
\bottomrule
\end{tabular}
\caption{Lines of Lean in each formalization. Lines of code do not include comments and blank lines. The second formalization reused the formalized background of the first, so only its new and changed files are counted.}
\label{tab:lines}
\end{table}

\section*{Acknowledgments}
We thank Jos\'e Samper for comments and suggestions throughout the process of preparing the paper.
We thank Georg Loho, Olivia R\"ohrig and Martin Winter for organizing the workshop Polyhedra in
Lean at FU Berlin in 2026, which two members of our team attended. Its approach to polyhedral theory in Lean was essential to the convex geometry of our formalization. We are also grateful to Martin Winter for his suggestions and bibliographic information.

\newpage
\section*{Formalization links}
\begin{itemize}
\item Long formalization, GitHub: \href{https://github.com/smoralesduarte/kalai-d5-long/tree/7b4f7cc9fb100822fd756844fc40ceb785919e76}{\nolinkurl{https://github.com/smoralesduarte/kalai-d5-long}}
\item Long formalization, Palomar: \url{https://palomar-registry.org/entry?id=PALOMAR-2026-12-19-000167}
\item Short formalization, GitHub: \href{https://github.com/smoralesduarte/kalai-d5-short/tree/eaa11ff849089bfc8b84a96e41ccc9ba9bd69911}{\nolinkurl{https://github.com/smoralesduarte/kalai-d5-short}}
\item Short formalization, Palomar: \url{https://palomar-registry.org/entry?id=PALOMAR-2026-12-19-000177}
\end{itemize}
\bibliographystyle{plainnat}
\bibliography{Biblio}

@misc{Kitamura2026,
  author = {Kitamura, Kenta},
  title  = {Kalai's {$3^d$} Conjecture in Dimension Five},
 year = {2026},
 note = {11 October 2026},
 howpublished = {\url{https://github.com/KitaKen1/kalai-three-pow-five}},
}

@article{Kalai1989,
  author  = {Kalai, Gil},
  title   = {The number of faces of centrally-symmetric polytopes},
  journal = {Graphs and Combinatorics},
  year    = {1989},
  volume  = {5},
  number  = {1},
  pages   = {389--391},
  doi     = {10.1007/BF01788696}
}

@incollection{BilleraBjorner2017,
  author    = {Billera, Louis J. and Bj{\"o}rner, Anders},
  title     = {Face numbers of polytopes and complexes},
  booktitle = {Handbook of Discrete and Computational Geometry},
  edition   = {Third},
  editor    = {Goodman, Jacob E. and O'Rourke, Joseph and T{\'o}th, Csaba D.},
  publisher = {CRC Press},
  address   = {Boca Raton, FL},
  year      = {2017},
  chapter   = {17},
  doi       = {10.1201/9781315119601-17}
}

@incollection{BayerLee1993,
  author    = {Bayer, Margaret M. and Lee, Carl W.},
  title     = {Combinatorial aspects of convex polytopes},
  booktitle = {Handbook of Convex Geometry, Vol.~A},
  editor    = {Gruber, Peter M. and Wills, J{\"o}rg M.},
  publisher = {North-Holland},
  address   = {Amsterdam},
  year      = {1993},
  pages     = {485--534}
}

@incollection{Kalai1994,
  author    = {Kalai, Gil},
  title     = {Some aspects of the combinatorial theory of convex polytopes},
  booktitle = {Polytopes: Abstract, Convex and Computational},
  editor    = {Bisztriczky, T. and McMullen, P. and Schneider, R. and Ivi{\'c} Weiss, A.},
  series    = {NATO Advanced Science Institutes Series C: Mathematical and Physical Sciences},
  volume    = {440},
  publisher = {Kluwer Academic Publishers},
  address   = {Dordrecht},
  year      = {1994},
  pages     = {205--229}
}

@incollection{KleeNovik2016,
  author    = {Klee, Steven and Novik, Isabella},
  title     = {Face enumeration on simplicial complexes},
  booktitle = {Recent Trends in Combinatorics},
  series    = {The IMA Volumes in Mathematics and its Applications},
  volume    = {159},
  publisher = {Springer},
  address   = {Cham},
  year      = {2016},
  doi       = {10.1007/978-3-319-24298-9_26},
  eprint    = {1505.06380},
  archivePrefix = {arXiv},
  primaryClass  = {math.CO}
}

@inproceedings{Novik2022,
  author    = {Novik, Isabella},
  title     = {Face numbers: the upper bound side of the story},
  booktitle = {Proceedings of the International Congress of Mathematicians 2022, Vol.~6},
  publisher = {EMS Press},
  address   = {Berlin},
  year      = {2022},
  pages     = {4622--4644},
  doi       = {10.4171/ICM2022/43}
}

@article{BB,
  author  = {Bayer, Margaret M. and Billera, Louis J.},
  title   = {Generalized {Dehn--Sommerville} relations for polytopes,
             spheres and {Eulerian} partially ordered sets},
  journal = {Inventiones Mathematicae},
  year    = {1985},
  volume  = {79},
  number  = {1},
  pages   = {143--157},
  doi     = {10.1007/BF01388660}
}

@article{SWZ,
  author  = {Sanyal, Raman and Werner, Axel and Ziegler, G{\"u}nter M.},
  title   = {On {Kalai}'s conjectures concerning centrally symmetric polytopes},
  journal = {Discrete \& Computational Geometry},
  year    = {2009},
  volume  = {41},
  number  = {2},
  pages   = {183--198},
  doi     = {10.1007/s00454-008-9104-8}
}

@article{PUY,
  author  = {Pineda-Villavicencio, Guillermo and Ugon, Julien and Yost, David},
  title   = {The excess degree of a polytope},
  journal = {SIAM Journal on Discrete Mathematics},
  year    = {2018},
  volume  = {32},
  number  = {3},
  pages   = {2011--2046},
  doi     = {10.1137/17M1131994}
}

@article{BaranyLovasz1982,
  author  = {B{\'a}r{\'a}ny, Imre and Lov{\'a}sz, L{\'a}szl{\'o}},
  title   = {{Borsuk}'s theorem and the number of facets of centrally symmetric polytopes},
  journal = {Acta Mathematica Academiae Scientiarum Hungarica},
  year    = {1982},
  volume  = {40},
  number  = {3--4},
  pages   = {323--329},
  doi     = {10.1007/BF01903592}
}

@article{FreijHenzeSchmittZiegler2013,
  author  = {Freij, Ragnar and Henze, Matthias and Schmitt, Moritz W. and Ziegler, G{\"u}nter M.},
  title   = {Face numbers of centrally symmetric polytopes produced from split graphs},
  journal = {The Electronic Journal of Combinatorics},
  year    = {2013},
  volume  = {20},
  number  = {2},
  pages   = {P32},
  doi     = {10.37236/3315}
}

@misc{ChambersPortnoy2023,
      title={A note on Kalai's $3^d$ Conjecture}, 
      author={Gregory R. Chambers and Elia Portnoy},
      year={2023},
      eprint={2211.09215},
      archivePrefix={arXiv},
      primaryClass={math.CO},
      url={https://arxiv.org/abs/2211.09215}, 
}

@article{SanyalWinter2025,
  author  = {Sanyal, Raman and Winter, Martin},
  title   = {{Kalai}'s $3^d$ conjecture for unconditional and locally anti-blocking polytopes},
  journal = {Proceedings of the American Mathematical Society},
  year    = {2025},
  volume  = {153},
  number  = {1},
  pages   = {279--290},
  doi     = {10.1090/proc/16909}
}

@article{Stanley1987,
  author  = {Stanley, Richard P.},
  title   = {On the number of faces of centrally-symmetric simplicial polytopes},
  journal = {Graphs and Combinatorics},
  year    = {1987},
  volume  = {3},
  number  = {1},
  pages   = {55--66},
  doi     = {10.1007/BF01788529}
}

@misc{AlphaEvolve,
  author       = {Novikov, Alexander and V{\~u}, Ng{\^a}n and Eisenberger, Marvin and Dupont, Emilien and
                  Huang, Po-Sen and Wagner, Adam Zsolt and Shirobokov, Sergey and Kozlovskii, Borislav and
                  Ruiz, Francisco J. R. and Mehrabian, Abbas and Kumar, M. Pawan and See, Abigail and
                  Chaudhuri, Swarat and Holland, George and Davies, Alex and Nowozin, Sebastian and
                  Kohli, Pushmeet and Balog, Matej},
  title        = {{AlphaEvolve}: A coding agent for scientific and algorithmic discovery},
  howpublished = {arXiv:2506.13131},
  year         = {2025},
  doi          = {10.48550/arXiv.2506.13131}
}

@misc{Autoresearch,
  author       = {Karpathy, Andrej},
  title        = {autoresearch},
  howpublished = {\url{https://github.com/karpathy/autoresearch}},
  year         = {2026},
  note         = {Accessed 30 November 2026}
}

@article{BilleraLee1981,
  author  = {Billera, Louis J. and Lee, Carl W.},
  title   = {A proof of the sufficiency of {McMullen}'s conditions for $f$-vectors of simplicial convex polytopes},
  journal = {Journal of Combinatorial Theory, Series A},
  year    = {1981},
  volume  = {31},
  number  = {3},
  pages   = {237--255},
  doi     = {10.1016/0097-3165(81)90058-3}
}

@article{Caratheodory1907,
  author  = {Carath{\'e}odory, Constantin},
  title   = {{\"U}ber den {V}ariabilit{\"a}tsbereich der {K}oeffizienten von {P}otenzreihen, die gegebene {W}erte nicht annehmen},
  journal = {Mathematische Annalen},
  year    = {1907},
  volume  = {64},
  number  = {1},
  pages   = {95--115},
  doi     = {10.1007/BF01449883}
}

@misc{ClaudeScientists,
  author       = {{Anthropic}},
  title        = {Expanding our support for scientists},
  howpublished = {\url{https://www.anthropic.com/news/expanding-support-for-scientists}},
  year         = {2026},
  note         = {Published 27 August 2026; accessed 27 November 2026}
}

@misc{Comparator,
  author       = {{Lean FRO}},
  title        = {Comparator},
  howpublished = {\url{https://github.com/leanprover/comparator}},
  year         = {2025},
  note         = {Part of {Lean} as \texttt{lake comparator} since v4.35.0; accessed 27 November 2026}
}

@article{Dehn1916,
  author  = {Dehn, Max},
  title   = {{\"U}ber die {S}tarrheit konvexer {P}olyeder},
  journal = {Mathematische Annalen},
  year    = {1916},
  volume  = {77},
  number  = {4},
  pages   = {466--473},
  doi     = {10.1007/BF01456962}
}

@misc{FLTLean,
  author       = {Buzzard, Kevin and Taylor, Richard},
  title        = {{FLT}},
  howpublished = {\url{https://github.com/ImperialCollegeLondon/FLT}},
  year         = {2025},
  note         = {Accessed 30 November 2026}
}

@article{Hanner1956,
  author  = {Hanner, Olof},
  title   = {Intersections of translates of convex bodies},
  journal = {Mathematica Scandinavica},
  year    = {1956},
  volume  = {4},
  pages   = {65--87},
  doi     = {10.7146/math.scand.a-10456}
}

@article{KreinMilman1940,
  author  = {Krein, Mark and Milman, David},
  title   = {On extreme points of regular convex sets},
  journal = {Studia Mathematica},
  year    = {1940},
  volume  = {9},
  number  = {1},
  pages   = {133--138},
  doi     = {10.4064/sm-9-1-133-138}
}

@inproceedings{Lean4,
  author    = {de Moura, Leonardo and Ullrich, Sebastian},
  title     = {The {Lean} 4 theorem prover and programming language},
  booktitle = {Automated Deduction -- {CADE} 28},
  series    = {Lecture Notes in Computer Science},
  year      = {2021},
  volume    = {12699},
  pages     = {625--635},
  publisher = {Springer},
  doi       = {10.1007/978-3-030-79876-5_37}
}

@misc{LeanBlueprint,
  author       = {Massot, Patrick},
  title        = {leanblueprint},
  howpublished = {\url{https://github.com/PatrickMassot/leanblueprint}},
  year         = {2021},
  note         = {Accessed 30 November 2026}
}

@misc{LeanLSPMCP,
  author       = {Dressler, Oliver},
  title        = {lean-lsp-mcp: {Lean} theorem prover {MCP}},
  howpublished = {\url{https://github.com/oOo0oOo/lean-lsp-mcp}},
  year         = {2025},
  note         = {Accessed 30 November 2026}
}

@inproceedings{LeanSearch,
  author    = {Gao, Guoxiong and Ju, Haocheng and Jiang, Jiedong and Qin, Zihan and Dong, Bin},
  title     = {A semantic search engine for {Mathlib4}},
  booktitle = {Findings of the Association for Computational Linguistics: {EMNLP} 2024},
  year      = {2024},
  pages     = {8001--8013},
  publisher = {Association for Computational Linguistics},
  doi       = {10.18653/v1/2024.findings-emnlp.470}
}

@misc{Loogle,
  author       = {Breitner, Joachim},
  title        = {Loogle!},
  howpublished = {\url{https://loogle.lean-lang.org/}},
  year         = {2023},
  note         = {Accessed 27 November 2026}
}

@inproceedings{Mathlib,
  author    = {{The mathlib Community}},
  title     = {The {Lean} mathematical library},
  booktitle = {Proceedings of the 9th {ACM} {SIGPLAN} International Conference on Certified Programs and Proofs},
  year      = {2020},
  pages     = {367--381},
  publisher = {ACM},
  doi       = {10.1145/3372885.3373824}
}

@misc{MCP,
  author       = {{Anthropic}},
  title        = {Introducing the {Model Context Protocol}},
  howpublished = {\url{https://www.anthropic.com/news/model-context-protocol}},
  year         = {2024},
  note         = {Published 25 November 2024; accessed 30 November 2026}
}

@misc{Nanoda,
  author       = {Bailey, Chris},
  title        = {nanoda},
  howpublished = {\url{https://github.com/ammkrn/nanoda_lib}},
  year         = {2020},
  note         = {Accessed 27 November 2026}
}

@misc{Palomar,
  author       = {Avigad, Jeremy and Ballard, Matthew and De Dios, Jaume and Guillen, Nestor and Kra, Bryna and Morrison, Kim and Tao, Terence and Vakil, Ravi and Venkatesh, Akshay},
  title        = {Palomar: a registry of {Lean}-verified mathematics},
  howpublished = {\url{https://palomar-registry.org/statement}},
  year         = {2026},
  note         = {Published 18 August 2026; accessed 27 November 2026}
}

@misc{PFRLean,
  author       = {Anderson, Aaron and Bak{\v{s}}ys, Mantas and Bayer, Jonas and Collares, Mauricio and
                  Degenne, R{\'e}my and Dillies, Ya{\"e}l and Eltschig, Ben and Gou{\"e}zel, S{\'e}bastien and
                  Kyt{\"o}l{\"a}, Kalle and Lewis, Rob and Lezeau, Paul and Luccioli, Lorenzo and
                  Macbeth, Heather and Massot, Patrick and Mellendijk, Arend and Miller, Kyle and
                  Monticone, Pietro and Morrison, Kim and Nash, Oliver and Song, Utensil and
                  Tao, Terence and van Doorn, Floris and Wilshaw, Sky and Wu, Lawrence},
  title        = {Formalization of the Polynomial {Freiman}--{Ruzsa} Conjecture of {Marton}},
  howpublished = {\url{https://github.com/teorth/pfr}},
  year         = {2023},
  note         = {Accessed 30 November 2026}
}

@misc{PolyhedraLean,
  author       = {Loho, Georg and R{\"o}hrig, Olivia and Winter, Martin},
  title        = {Polyhedra in {Lean}},
  howpublished = {\url{https://github.com/ooovi/Polyhedral}},
  year         = {2026},
  note         = {Accessed 27 November 2026}
}

@article{Stanley1980,
  author  = {Stanley, Richard P.},
  title   = {The number of faces of a simplicial convex polytope},
  journal = {Advances in Mathematics},
  year    = {1980},
  volume  = {35},
  number  = {3},
  pages   = {236--238},
  doi     = {10.1016/0001-8708(80)90050-X}
}

@article{Whiteley1984,
  author  = {Whiteley, Walter},
  title   = {Infinitesimally rigid polyhedra. {I}. {S}tatics of frameworks},
  journal = {Transactions of the American Mathematical Society},
  year    = {1984},
  volume  = {285},
  number  = {2},
  pages   = {431--465},
  doi     = {10.1090/S0002-9947-1984-0752486-6}
}

@book{Ziegler1995,
  author    = {Ziegler, G{\"u}nter M.},
  title     = {Lectures on Polytopes},
  series    = {Graduate Texts in Mathematics},
  volume    = {152},
  publisher = {Springer},
  year      = {1995},
  doi       = {10.1007/978-1-4613-8431-1}
}

\end{document}